\documentclass[a4paper,11pt,reqno]{amsart}
\usepackage[T1]{fontenc}
\usepackage{lmodern}
\usepackage[marginparwidth=0pt,textwidth=154mm,textheight=239mm,centering,headsep=6mm]{geometry}
\usepackage{amssymb,mathtools,microtype,booktabs,enumitem,needspace}
\usepackage{tikz,flafter}
\usepackage{hyperref}
\hypersetup{hidelinks,pdfauthor={Domenico Frijio},
 pdftitle={External bisections of cubic graphs with a perfect matching},
 pdfsubject={The Ban--Linial conjecture and the perfect matching condition},
 pdfkeywords={cubic graphs, perfect matchings, external bisections}}
\newtheorem{theorem}{Theorem}[section]
\newtheorem{lemma}[theorem]{Lemma}
\newtheorem{corollary}[theorem]{Corollary}
\newtheorem{proposition}[theorem]{Proposition}
\theoremstyle{definition}
\newtheorem{example}[theorem]{Example}
\setlist[enumerate,1]{label=\textup{(\roman*)},ref=\textup{(\roman*)},
 leftmargin=2.65em,topsep=4pt,itemsep=3pt,parsep=0pt}
\setlist[enumerate,2]{label=\textup{(\Roman*)},leftmargin=2.8em,topsep=3pt,itemsep=2pt}
\newcommand{\sg}{\sigma}
\newcommand{\test}[1]{\textsf{\small #1}}
\newcommand{\key}[1]{\par\Needspace{3\baselineskip}\smallskip\noindent\emph{#1.}\enspace}
\newcommand{\Petersen}{\mathsf{P}}
\newcommand{\secref}[1]{Section~\ref{#1}}
\newcommand{\inc}[1]{\mathbf1_{\{#1\}}}
\newcommand{\row}[1]{\textup{(#1)}}
\allowdisplaybreaks[1]
\tikzset{site/.style={draw,circle,inner sep=0pt,minimum size=5.1mm,fill=white,
 font=\small},dark/.style={fill=black,text=white},
 contact/.style={site,rectangle,minimum size=4.5mm},same/.style={line width=1.35pt},
 graph/.style={line width=.5pt,line cap=round,line join=round}}
\title[External bisections of cubic graphs]{External bisections of cubic graphs\\ with a perfect matching}
\author[D. Frijio]{Domenico Frijio\\
\href{https://orcid.org/0009-0005-2747-3961}{ORCID: 0009-0005-2747-3961}}
\address{Horizon Research}
\email{dfrijio@horizonrsc.com}
\date{}
\begin{document}
\begin{abstract}
We give a complete proof of the Ban--Linial conjecture for bridgeless cubic
graphs and of the stronger conjecture of Esperet, Mazzuoccolo and Tarsi.
Every connected loopless cubic multigraph with a perfect matching, other
than the Petersen graph, admits a $2$-bisection: a partition into two equal
classes, each inducing a matching and isolated vertices. More generally,
every connected loopless multigraph with degrees in $\{1,3\}$ and a perfect
matching, other than the Petersen graph, admits a balanced external partition
in which every edge incident with a leaf crosses the cut. The proof combines
matching-preserving reductions with a descent argument and finite verification
of local replacements and pentagon strips of arbitrary length.
\end{abstract}
\maketitle

\section{Introduction}\label{intro}

A cut of maximum size in a cubic graph puts at least two of the three
edges at each vertex across the cut. Otherwise moving that vertex alone
would enlarge the cut. Can we keep this local property and divide the
vertices equally?

Write a partition as a signing $\sg\colon V(G)\to\{+1,-1\}$. It is
\emph{balanced} if its sum is zero and \emph{external} if at least half the
edges at each vertex join unlike signs. In a cubic graph the second condition
says that each colour induces a graph of maximum degree one. A balanced
external partition is therefore a \emph{$2$-bisection}. We count parallel
edges separately. For simple cubic graphs this agrees with the usual
definition in terms of monochromatic components of order at most two.

Ban and Linial \cite{B} asked for an external bisection in every connected
cubic graph except the Petersen graph $\Petersen$. Bridges change the answer.
Esperet, Mazzuoccolo and Tarsi \cite{E} found counterexamples and proposed
that the existence of a perfect matching is enough. Conjecture~9 of their preprint
uses the language of $4$-weak bisections, which in the cubic case gives
precisely the condition above. We prove the following form.

\begin{theorem}\label{main}
Let $G$ be a finite connected loopless multigraph with all degrees in
$\{1,3\}$. If $G$ has a perfect matching and $G\not\cong\Petersen$, then
$G$ has a balanced external partition. In particular every edge incident
with a leaf crosses the cut.
\end{theorem}

\begin{corollary}\label{cubic}
Let $G$ be a connected loopless cubic multigraph other than $\Petersen$.
Then $G$ has a $2$-bisection if it has a perfect matching. In particular,
it has a $2$-bisection if it has at most two bridges.
\end{corollary}
\begin{proof}
The first assertion is Theorem~\ref{main}. For the second, fix $S\subseteq V(G)$ and let $q$ count the
odd components of $G-S$.
Each has odd edge boundary. At most two of these boundaries have size one,
so $3q\le 3|S|+4$. Since $q$ and $|S|$ have the same parity, $q\le|S|$.
Apply Tutte's theorem \cite{T} and then Theorem~\ref{main}.
\end{proof}

\subsection{The role of the matching}
Petersen's theorem \cite{P} guarantees a perfect matching in the bridgeless
cubic case. In fact there are exponentially many such matchings \cite{Many}.
This is the setting of the usual Ban--Linial conjecture
\cite[Conjecture~1.1]{A}, treated in Liu's recent preprint \cite{L}.
The distinction between the two settings can already be seen at a single
bridge. Each component left by deleting the bridge has odd order.
A bisection must give the two components opposite imbalances. At the same time the
colours at the ends of the bridge determine how much freedom remains at
those vertices. A perfect matching has to use the bridge. Removing the
matching leaves cycles covering all cubic vertices, even when there are
arbitrarily many bridges.

For instance, take a cycle of length $k\ge3$. At each vertex attach,
by a single edge, a separate copy of $K_4$ with one edge subdivided,
using the subdivision vertex for the attachment. The $k$ bridges
together with two disjoint old edges in each copy form a perfect
matching.

Here is the obstruction of Esperet, Mazzuoccolo and Tarsi
\cite[Proposition~8]{E} on 22 vertices. Subdivide one edge in each of
three disjoint copies of $K_{3,3}$ and join the three new vertices to a
single vertex $v$. All three new edges are bridges, so no perfect matching
exists. In a copy of $K_{3,3}-e$, the two full-degree vertices in a part
must have the same sign. Otherwise each sign would occur at least twice in
the opposite part. The other full-degree pair must have the opposite sign.
The two remaining old vertices are now forced to agree with their respective
parts. Thus the six old vertices balance. The subdivision vertex sees one
old neighbour of each sign and must oppose $v$. Summing over the three
copies and $v$ gives $-2\sg(v)$. The two classes therefore differ in size by two.

There is a useful interpretation of the leaf condition. Let $e$ be an
edge of a connected cubic graph avoided by some perfect matching.
Subdivide $e$ once and attach a leaf to the new vertex. The original
matching together with the pendant edge covers the enlarged graph,
even if the original graph is $\Petersen$. Theorem~\ref{main} gives opposite signs at
the two new vertices. Hence the original vertices balance exactly, while
the subdivision vertex has at least one original neighbour of the opposite
sign. The leaf records an incidence whose contribution to the cut is
prescribed.

The restriction to connected graphs is necessary. In $K_{3,3}$ the majority sign on one side
forces every vertex on the other side to take its opposite sign.
Thus every external partition of $K_{3,3}$ is balanced. The disjoint
union $\Petersen\cup K_{3,3}$ has a perfect matching and no external
bisection. In this example the second component cannot compensate for the first.

\subsection{Relation to other bisection problems}
The $2$ in a $2$-bisection limits the order of each monochromatic
component. The word bisection requires equality of the two class sizes.
Relaxing either condition leads to a different problem.

\key{Components}
Decomposition by maximum degree goes back to Lov\'asz \cite{Lov}.
For the relation between defect and component size see Wood \cite{Wood},
and for the size of a bisection as an edge cut see Lee, Loh and Sudakov
\cite{LLS}. In a cubic graph, if $X,Y$ are the two parts, then
\[
             3(|X|-|Y|)=2\bigl(|E(G[X])|-|E(G[Y])|\bigr).
\]
In a $2$-bisection the two induced matchings consequently have the same
size. Their isolated vertices also occur in equal numbers. This gives the
isomorphic halves sought in Ando's conjecture, with a precise description
of both halves \cite{A}. Das, Pokrovskiy and Sudakov \cite{DPS} proved the
isomorphic bisection result for sufficiently large connected cubic graphs.
Allowing components of order three leads to the results of
\cite{CL3,E,MM}.

\key{Balance}
On $2h$ vertices a $2$-quasi-bisection allows class sizes $h-1,h+1$ as well
as $h,h$. Work on this question includes the case of oddness two
\cite{LHLZ}. DeVos and Nurse \cite{DN} treated graphs whose edges
decompose into a cycle and a tree, and graphs in which deleting the
edges of a cubic tree leaves a bipartite graph.
Mamleev and Shapko \cite{MS} and Hao, Luo and M\'a\v{c}ajov\'a \cite{H}
obtained general quasi-bisection results. The example above shows why the
last step from $h-1$ to $h$ needs a hypothesis. In a putative counterexample we will find two legal colourings with
opposite imbalances which differ on just four vertices.

\key{Edge colourings and flows}
In a properly $3$-edge-coloured cubic graph, two colour classes form even
cycles. Colour each cycle alternately. Balance holds on each cycle, and
only the third edge class can contribute monochromatic edges. This explains
the interest in snarks and in the odd cycles of $2$-factors
\cite{Snarks,Odd,Worse}. Results for special families include
claw-free graphs \cite{Claw,CL,EO}, cycle permutation graphs \cite{A},
treelike snarks \cite{Tree,Z} and Halin snarks \cite{Li}.

Balanced valuations relate cuts to nowhere-zero flows
\cite{GZ,J,Steffen}. In particular a circular flow number less than five
suffices for a $2$-bisection \cite[Proposition~5]{E}. The threshold five has
been studied both structurally and computationally \cite{EMT5,GMZ}.
Flow conservation forces the value on a bridge to vanish. Even the
general $6$-flow theorem \cite{Seymour} therefore has a bridgeless
hypothesis. The same divide appears in the study of perfect matching covers
\cite{EM,MSc,MSi,Maz}. A bridge belongs to every perfect matching, so
neither of the other edges at its cubic endpoint belongs to any.
The hypothesis in Theorem~\ref{main} asks only for one perfect matching.

\subsection{Method and contributions}
We use the descent interval of Hao, Luo and M\'a\v{c}ajov\'a
\cite[Lemma~3.1]{H}. The choice of a least mixed colouring, the linked
stars, the auxiliary configurations and the strip of pentagons are due to
Liu \cite[\S\S3--6]{L}. We give the argument in full because changes in
the reductions affect the later boundary cases.

Three points account for the extension.
\begin{enumerate}
\item Suppression may leave a vertex of degree one. Allowing leaves keeps
      the induction closed. Two fixed signs at each leaf then make the
      cost of every flip obey the same cubic formula.
\item The reductions in \secref{reduct} preserve a perfect matching.
      They leave triangles in configurations where an argument for
      bridgeless graphs can impose stronger cycle restrictions. We track
      coincident neighbours explicitly and exclude two small induced
      subgraphs by contraction.
\item We use the matching again when a properly coloured exterior breaks
      into components. Two bridges cannot meet. This elementary fact
      forces a path between branches in the two places where connectivity
      alone would be insufficient.
\end{enumerate}

Sections~\ref{fork}--\ref{centres} give the descent and the extremal
choice of stars. Sections~\ref{aux} and~\ref{local} prepare the local
changes. We then prove that every boundary vertex of the extremal
collection is passive, subject to one strip lemma, and finish the proof
in \secref{end}. Section~\ref{strip} proves the strip lemma independently
of passivity. The appendix specifies the finite verification.

\section{Reductions preserving a perfect matching}\label{reduct}

Suppose Theorem~\ref{main} fails. Choose a counterexample $G$ of minimum
order and fix a perfect matching $M$. The order of $G$ is even. Summing
degrees on either side of a bridge shows that side has odd order.
Consequently every bridge lies in $M$. We shall use repeatedly the fact
that two bridges cannot meet.

We record the small calculations needed when a reduction gives
$\Petersen$. Write its vertices as $x_i=i$ and $y_i=5+i$ for
$i=0,\ldots,4$. The edges are $x_ix_{i+1},x_iy_i,y_iy_{i+2}$, with
subscripts taken modulo five. An
\emph{agreement} is an edge with equal signs at its ends. A vertex with
no agreement is \emph{free}.

\begin{figure}[htbp]
\centering
\begin{tikzpicture}[graph,x=1mm,y=1mm]
\begin{scope}
\foreach \v/\x/\y in {a/7/29,b/41/29,p/24/21,k/24/0}
  \node[site] (\v) at (\x,\y) {$\v$};
\foreach \v/\x/\y in {C/0/13,D/48/13,t/24/11}
  \node[site,dark] (\v) at (\x,\y) {$\v$};
\draw (C)--(a)--(b)--(D)--(k)--(C) (a)--(p)--(b) (p)--(t)--(k);
\node at (24,-7) {$(\mathrm{i})\quad H_7$};
\end{scope}
\begin{scope}[xshift=79mm]
\foreach \v/\x/\y in {a/0/25,b/48/25,x/0/3,y/48/3,p/14/14,h/34/14}
  \node[site] (\v) at (\x,\y) {$\v$};
\foreach \v/\x/\y in {C/24/29,D/24/0,u/24/14}
  \node[site,dark] (\v) at (\x,\y) {$\v$};
\draw (C)--(a)--(x)--(D)--(y)--(b)--(C)
 (a)--(p)--(x) (b)--(h)--(y) (p)--(u)--(h);
\node at (24,-7) {$(\mathrm{ii})\quad H_9$};
\end{scope}
\end{tikzpicture}
\caption{The two induced subgraphs excluded by contraction. Each black
vertex has one edge to the exterior.}\label{fragments}
\end{figure}
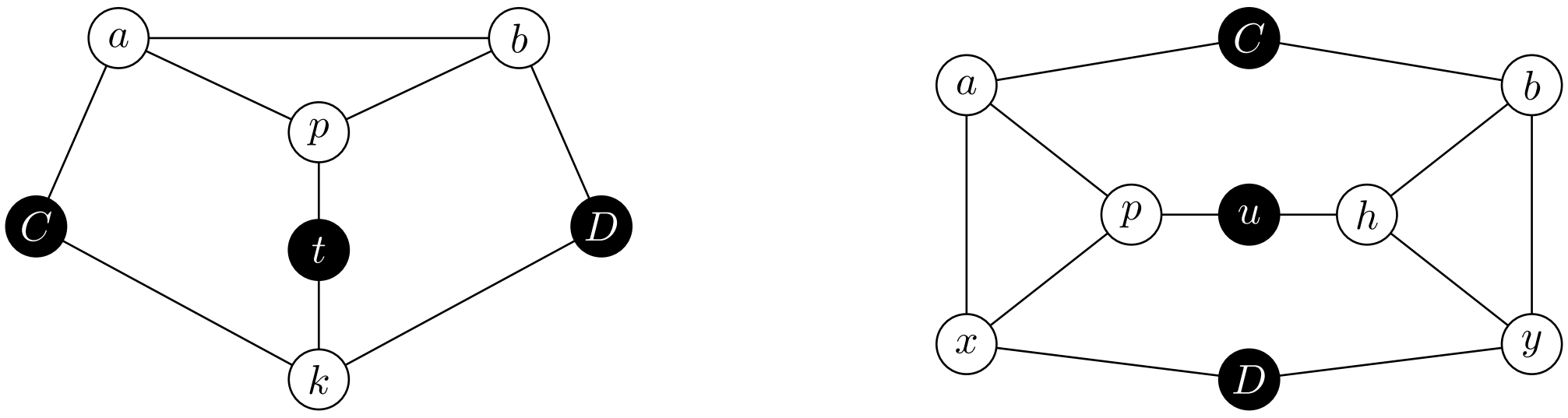

\begin{lemma}\label{pet}
The following assertions hold.
\begin{enumerate}
\item $\Petersen$ has no external bisection. In $\Petersen-e$ there is a
      balanced signing with at most one agreement at each vertex, the
      ends of $e$ positive and either specified end free.
\item Delete two distinct edges of $\Petersen$. Attach their four loose
      ends in any order to a new square, one per corner. The resulting
      graph has an external bisection.
\item Replace a vertex of $\Petersen$ by either graph in
      Figure~\ref{fragments}, assigning the three old neighbours to the
      three terminals in any order. The result has an external bisection.
\end{enumerate}
\end{lemma}
\begin{proof}
Enumerate binary words with equally many zeros and ones, rejecting a word
as soon as the three incidences at some vertex include two agreements.
For the deletion test retain the signs and freedom required in \row{i}.
There are $15\cdot2$ choices for that test. For \row{ii} there are 30
pairs of adjacent edges and 75 disjoint pairs, giving
$30\cdot12+75\cdot24=2160$ lists of ends. In \row{iii} there are
$10\cdot 3!=60$ trials per graph. The suite \test{reductions} performs
these enumerations. Only the intact $\Petersen$ has no acceptable word.
\end{proof}

\begin{lemma}\label{simple}
The graph $G$ is simple and has no cycle of length four.
\end{lemma}
\begin{proof}
A single edge and a triple edge each form a whole component and admit
opposite signs. We deal first with a double edge and an induced diamond
$K_4-e$. Delete the two ends of the double edge or all four vertices of
the diamond. In either case join the two outside ends. If they coincide,
omit the loop and leave their common endpoint of degree one.

The reduced graph is connected. By parity, $M$ uses both attachments or
neither. In the first case use the new edge in the reduced matching.
At a common endpoint only the second case is possible. By minimality we
can bisect the reduced graph, with the possible exception of $\Petersen$.

For a double edge give its ends opposite signs, choosing the first to
oppose its outside neighbour. The second attachment can agree only if
the suppressed edge agreed. At a common endpoint the remaining edge
already crosses, so one agreement is harmless. For a diamond give the
two corners of internal degree two signs opposite their respective
outside neighbours. If the corners agree, put both other vertices
opposite them. If they differ, give the other vertices opposite signs.
Both restorations preserve balance. When the reduced graph is
$\Petersen$, use Lemma~\ref{pet}\row{i} and reserve the free end for
any agreeing attachment.

A chorded square gives a diamond or $K_4$, and $K_4$ admits a bisection.
For an induced square split its four attachments into adjacent pairs in
cyclic order, so the two edges of each pair have the same membership in
$M$. Indeed, if exactly two attachments belong to $M$, the remaining
corners are matched along a square edge. Delete the square and join the
outside ends of each pair, again omitting a loop. The matching descends
as before. Each component contains a new edge or the endpoint of an
omitted loop, so there are at most two components.

First suppose each component has been bisected. If both new edges cross,
give every corner the sign opposite its outside neighbour. Each corner
then opposes its paired corner. Otherwise alternate around the square.
Choose the orientation to oppose both outside signs at the crossing
pair if there is one. An agreeing new edge can be replaced by an
agreement at either end. At an omitted loop at most one attachment
agrees. Counting incidences gives the same conclusion when the two
pairs have an outside endpoint in common.

If the entire reduction is $\Petersen$, Lemma~\ref{pet}\row{ii} applies.
If a separate component is $\Petersen$, delete its new edge and use
Lemma~\ref{pet}\row{i}. Its two corners must alternate. Either orientation
is possible, since we can choose which end is free and complement the
signing. Thus the other component can be treated first, even if it is
also $\Petersen$.
\end{proof}

\begin{lemma}\label{forbidden}
Neither $H_7$ nor $H_9$ occurs as an induced subgraph of $G$.
\end{lemma}
\begin{proof}
Contract the subgraph to a vertex, discarding its internal edges. Exactly
one attachment belongs to $M$. Parity would also allow three, but deleting
the terminals leaves an isolated vertex in $H_7$ and two disjoint triangles
in $H_9$. The contraction thus preserves a perfect matching.

If the contracted vertex is positive, replace it by a word of sum one
whose terminals are positive. Keep free the terminal at the one possible
agreement. The columns below specify which terminal is free, in the order
of the first three letters. A one denotes a positive sign.
\[
\begin{array}{c@{\qquad}ccc}
\text{vertex order}&\text{first}&\text{second}&\text{third}\\ \hline
CDtabpk   &1110010&1110010&1110100\\
CDuabxyph &111000110&111010010&111011000
\end{array}
\]
Complement for a negative vertex. If contraction produces $\Petersen$,
use Lemma~\ref{pet}\row{iii}.
\end{proof}

\section{Descent and the four-vertex choice}\label{fork}

\subsection{Accounting for leaves}
Give every leaf two auxiliary neighbours of fixed signs $+$ and $-$.
Call these neighbours \emph{fixed ends} and all original vertices
\emph{real}. Each real vertex now has degree three. Only real vertices
can be flipped. The charge $Q$ is the sum of their signs. The cost $c$
counts all agreements, including those at fixed ends. Complementation
reverses all real signs and exchanges the names of the two fixed ends
at each leaf.

Call a signing \emph{legal} if every real vertex has at most one
agreement. The two fixed edges at an original leaf already give one
agreement. Its original edge must therefore cross. Thus a legal signing
of charge zero is exactly what we seek. For a set $S$ of real vertices let $Q(S)$ be their sign sum, and
let $a(S)$ count agreements on the edge boundary $\delta(S)$ in the
augmented graph. Flipping all of $S$ gives
\[
             \Delta Q=-2Q(S),\qquad \Delta c=|\delta(S)|-2a(S).
\]
Only boundary edges can change their agreement status.

A vertex with one agreement is
\emph{matched} and its like-signed neighbour is its \emph{mate}. These
terms refer to the current signing, independently of $M$. An edge joining
unlike signs is \emph{proper}. For a matched real vertex entered along a
proper edge, its \emph{tip} is the neighbour on its other proper edge.

When we delete a set of real vertices we retain all fixed ends. A fixed
end may receive an agreement, serve as a mate, or be a tip. It is never
an internal path vertex. If it is a contact of the deleted set, it is
isolated in the exterior. Every contact flipped below has an exterior
edge and is therefore real. Distances to a match are measured to matched
real vertices.

\subsection{A least mixed signing}
Direct each edge of the cube of signings towards lower cost. Flipping a
vertex incident with $k$ agreements changes the cost by $3-2k$.
The sinks are precisely the legal signings. They all have nonzero charge
by our choice of $G$.

A signing is \emph{mixed} if it has descending paths to sinks with
opposite signs of charge. If none were mixed, the sign of a reachable
sink would be constant along every cube edge. Connectivity of the cube
and complementation give a contradiction. Let $m$ be the least cost of
a mixed signing. The same argument gives the following rule.
\begin{equation}\label{barrier}
 \text{No walk entirely below cost $m$ joins sinks of opposite charge signs.}
\end{equation}

\begin{lemma}\label{star}
There is an induced star with centre $C$ and arms $A,B,J$. Its exterior
has a legal signing of charge zero and cost $m-5$. Each arm has two
outside neighbours of opposite signs. All six are distinct and free
in the exterior. Giving the arms sign $s$ and the centre sign $-s$
yields a sink of charge $2s$ and cost $m-2$ for either $s\in\{+1,-1\}$.
\end{lemma}
\begin{proof}
Fix a mixed signing of cost $m$. Each downward move leads to a unique
sign of eventual sink charge. Separate the moves into two groups according
to that sign. Moves in opposite groups cannot have a common descendant.

\key{The possible agreeing components}
Two vertices giving moves in opposite groups must be adjacent, of the
same sign and incident with two agreements each. Indeed, nonadjacent
moves commute, and adjacent opposite signs only increase each other's
agreeing degrees when flipped. Two adjacent vertices with three
agreements each can also be flipped in either order. If their agreeing
degrees are two and three, flip the former, the latter, then the former
again. All three steps decrease the cost. The final state is the one obtained
by flipping just the three-agreement vertex.
For a pair in opposite groups, reversing both vertices preserves cost
and exchanges their two successors. We obtain another least mixed signing.

Every eligible vertex therefore has the same sign, say positive, and
agreeing degree two. Each group is completely adjacent to the other, so
has size at most two. Every agreeing neighbour outside the groups has
agreeing degree one. The component containing the moves is consequently
a path on four or five vertices, a triangle or a square. All other
nontrivial agreeing components are single edges.

\key{The interval}
For either sign let $r_\pm$ be the number of edges of that sign less
the maximum matching size in that colour, counting fixed ends. If $n_+$
is the number of positive real vertices, the interval
\[
                        [\,n_+-r_+,\,n_++r_-\,]
\]
can only shrink under descent \cite[Lemma~3.1]{H}. A positive move
removes at least two positive edges and loses at most one edge of a
maximum matching. It creates at most one negative edge. The other move
is symmetric. Both deficits vanish at a sink.

The interval must contain integers on both sides of $|V(G)|/2$. This
rules out the four-vertex path, whose interval has width one. The other
three cases have width two and $r_-=0$, so $Q=2$. Lemma~\ref{simple}
excludes the square. In a triangle each outside neighbour is real and
must already be matched. Otherwise flipping its triangle neighbour
balances legally. Reversing two vertices from opposite groups now gives
an agreeing degree of three or at least four eligible vertices. The
first is impossible and the second would force a square.

\key{The path on five vertices}
Write this path $x,a,b,c,y$. Let $a',z,c'$ be the negative neighbours
of $a,b,c$, respectively. Flipping $b$ balances and removes the positive
defects. Hence $z$ is matched, with mate $z'$ and other proper neighbour
$d$. It is real. If $z=a'$ or $z=c'$, reversing the corresponding pair
of adjacent moves gives agreeing degree three at $z$.

Reverse $a,b$. The negative path $a',a,b,z,z'$ has five distinct vertices,
since $a'=z'$ would give a square. Its three internal vertices are
eligible, so $a'$ was free. Reversing $b,c$ gives the same conclusion
for $c'$. Apply this end-of-path observation to the internal vertex $z$
of the new path. Its exit $d$ is free there. Degrees and the absence of
squares keep $d$ away from the flipped vertices, so it was free before
the reversal as well. A proper fixed exit is automatically free.

Delete $b$ and its neighbours $a,c,z$ from the original mixed signing.
This removes charge two and five agreements. The three released mates
and three free exits give the required pairs. A repetition across arms
would make a square. Each extension adds exactly three agreements and
has charge $2s$.
\end{proof}

\begin{figure}[htbp]
\centering
\begin{tikzpicture}[graph,x=1mm,y=1mm]
\foreach \x/\title in {0/{$Q=-2$},49/{$Q=2$},98/{$Q=0$}}{
 \begin{scope}[xshift=\x mm]
 \foreach \i/\a in {0/A,1/B,2/J}{
  \node[contact] (p\i) at (14*\i-3.5,0) {$-$};
  \node[contact] (q\i) at (14*\i+3.5,0) {$+$};
  \node[site] (u\i) at (14*\i,11) {$\a$};
  \draw (p\i)--(u\i)--(q\i);
 }
 \node[site] (v) at (14,23) {$C$};
 \foreach \i in {0,1,2}{\draw (v)--(u\i);}
 \ifnum\x=0
   \node[site,dark] at (v) {$C$};
   \foreach \i in {0,1,2}{\draw[same] (u\i)--(p\i);}
 \fi
 \ifnum\x=49
   \foreach \i/\a in {0/A,1/B,2/J}{
   \node[site,dark] at (u\i) {$\a$}; \draw[same] (u\i)--(q\i);}
 \fi
 \ifnum\x=98
   \node[site,dark] at (v) {$C$};
   \node[site,dark] at (u0) {$A$};
   \node[contact] at (q0) {$-$};
   \draw[same] (v)--(u0) (u1)--(p1) (u2)--(p2);
 \fi
 \node at (14,-7) {\small\title};
 \end{scope}}
\end{tikzpicture}
\caption{The two phases of a fork and the zero-sum filling at $A$ after
one pin changes sign. Black circles are positive, white circles negative.
The squares carry their own signs. Heavy edges are agreements. The sums
refer to the four circles.}\label{forkfig}
\end{figure}
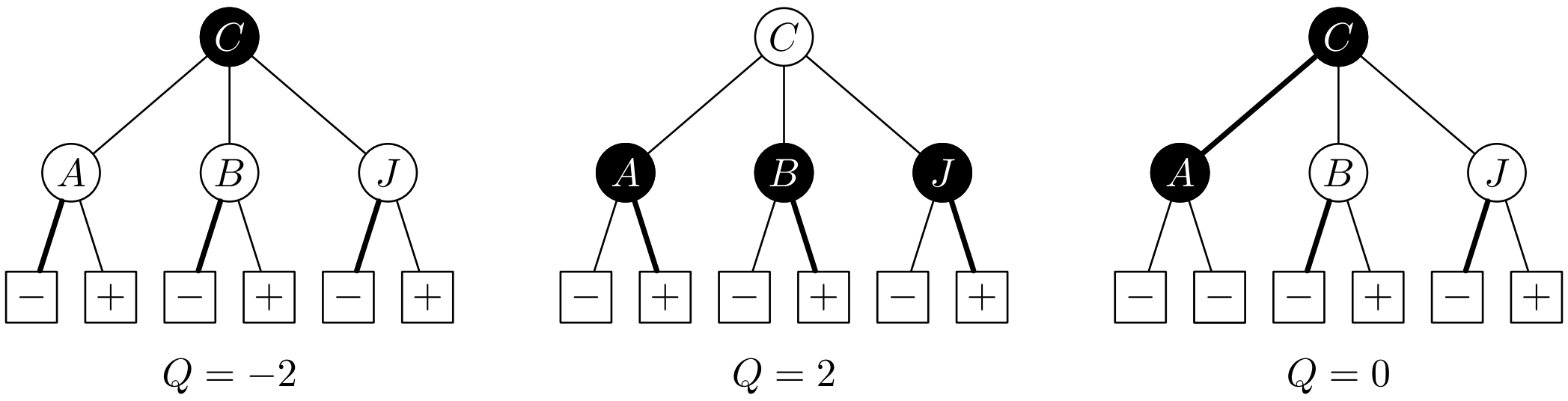

Call any such star with its signed exterior a \emph{fork}
(Figure~\ref{forkfig}). Its six
contacts are its \emph{pins}. The two pins of one arm form a \emph{row}
and are \emph{siblings}. The two sink extensions are the \emph{phases}.
To exchange phases, flip two arms, then the centre, then the last arm.
The successive extra costs are $1,2,1,0$. We shall also use the
\emph{zero-sum filling} at arm $A$. Give $C,A$ sign $s$ and $B,J$ sign
$-s$. This works when both pins at $A$ now have sign $-s$ and the other
rows are mixed with their $-s$ pins free.

\subsection{Restrictions on the pins}
Measure status in the exterior of the fork. The \emph{activity} of a
pin is its number of matched neighbours. It is \emph{passive} if this
number is zero and \emph{active} otherwise. The \emph{spare} at a vertex
is its one remaining neighbour after the specified incidences have
been accounted for.

\Needspace{12\baselineskip}
\begin{lemma}\label{walking}
The following restrictions hold in every fork exterior.
\begin{enumerate}
\item\label{wpath} On a proper path of three matched real vertices the ends
are mates. There is no proper path of five real vertices avoiding the
pins, with statuses matched, matched, free, matched, matched and no
internal mate pair.
\item\label{wtip} A matched neighbour of a pin has a free tip. Adjacent pins
on different rows cannot both be active.
\item\label{wspare} If a pin has activity one, its spare is a passive pin
on a different row. Two matched neighbours of one pin cannot be mates.
\item\label{wopposite} Two opposite pins on different rows cannot both be
active if either has activity two.
\end{enumerate}
\end{lemma}
\begin{proof}
\emph{Part \row{i}.}
Suppose the indicated path has no internal mate pair. Reverse its
vertices in order. A nonempty prefix with $a$ matched and $b$ free
vertices loses $a$ agreements. It has at most $2+b$ proper edges to
the outside, since each matched vertex has two proper edges and each
free one has three. The extra cost is at most one throughout, and the
last cost is at least one lower than the original. Exchange the phases
there, then undo the path. Since no path vertex is a pin, the costs
on the return walk are the same in reverse order. This violates
\eqref{barrier}. In the three-vertex case no path vertex can be a pin.

\smallskip\noindent
\emph{Part \row{ii}.}
We give the small walk calculation explicitly. Start with positive arms
and order the four star vertices $C,A,B,J$. For the first assertion add
a positive pin $p$ at $A$ and a proper path $p,t,v$ with $t,v$ matched.
For the second add adjacent pins $p^+,q^-$ at $A,B$ with matched neighbours
$t^-,w^+$, respectively. The latter two vertices cannot be adjacent,
since that would give a square. In both cases the stated incidences
exhaust the edges between moving vertices. The missing signs follow from
the mixed rows, the freedom of the pins and the one mate at each matched
vertex.

A state is a subset of the moving vertices. Crossing a cube edge toggles
one member. Retain the state if the number of agreements on all edges
incident with these vertices exceeds the starting number by at most one.
Breadth-first search from the empty set reaches $\{C,A,B,J\}$ in 10 and
12 steps, respectively. In the first case one walk, in the order
$C,A,B,J,p,t,v$ indexed from zero, is
\[
                        4,5,2,6,0,3,1,4,5,6.
\]
Coincidences among unmoved neighbours do not affect the count, since
each incidence contributes separately. The endpoints violate
\eqref{barrier}. The suite \test{walks} implements this search.

\smallskip\noindent
\emph{Part \row{iii}.}
Let $p$ have sign $s$ at $A$ and let $t$ be a matched neighbour.
Flip $p,t$. The tip of $t$ receives an agreement. The spare of $p$
can receive one if free or if it is the mate just released by $t$.
The two recipients have opposite signs. Use the zero-sum filling at $A$.
A tip which is a pin has sign $s$ on another row, so its seam is proper.
The same is true of a spare that is the sibling of $p$. This balances
unless the spare is a pin on another row or is matched to someone other
than $t$. In the first case it is passive by \row{ii}. In particular a
second matched neighbour cannot be the mate of $t$.

\smallskip\noindent
\emph{Part \row{iv}.}
First take activities one and two. The spare in \row{iii} is on the
third row, since the pin of activity two has both neighbours matched.
Up to complementation the sites are $p^+$ on $A$, its spare $q^-$ on
$B$, its matched neighbour $t^-$, and $n^-$ on $J$ with matched
neighbours $y^+,z^+$. Part \row{ii} prevents $t$ from touching $y,z$,
and \row{iii} prevents $y,z$ from being mates. The same cube search on
these ten vertices reaches the opposite phase in 16 steps at extra
cost at most one.

It remains to consider $p_i^+$ and $n_j^-$ of activity two on distinct
rows $i,j$. Flip both pins and their four matched neighbours. The four
tips are free and distinct by sign and the absence of squares. Each
receives one agreement. The two triples have opposite sums. Give the
two changed rows arms of signs $+,-$, respectively. Both rows then
have proper seams. Choose the third arm opposite its receiving pin, if
any, and the centre opposite that arm.

Failure requires both pins of the remaining row $k$ to receive an
agreement. Hence $p_i,p_k$ have a common matched neighbour, as do
$n_j,n_k$. The case of activities one and two forces both new pins
to have activity two. Starting with $(i,j)=(1,2)$, repeat for
$(1,3),(3,2),(2,1)$. For each sign we obtain a six-cycle alternating
between the three pins and three matched neighbours. The intermediate
vertices have six distinct external mates. Two on the same cycle share
a pin and cannot be mates by \row{iii}.

Delete the two cycles and the star. The cycles together have charge zero,
and the six mates become free. On these 16 vertices enumerate the
$2^{16}$ signings with the six outside signs fixed. A legal word of sum
zero exists, as checked by \test{caps} in the routine \texttt{rings}.
This gives the required contradiction.
\end{proof}

\subsection{Paths in an exterior}\label{paths}
A \emph{body} is a set of real vertices with its induced edges.
An edge leaving the body is a \emph{seam}. Its inside endpoint is its
\emph{owner} and its outside endpoint a \emph{contact}. To \emph{guard}
a contact means to require all its seams to be proper. In particular,
if one of two opposite contacts of an owner is flipped and guarded, the
other seam is proper as well.

We collect the path arguments used below. In each application contacts
are free in the exterior. Each owner has one contact or a mixed pair.
When a body contains a fork, three matched real vertices of its exterior
remain matched on deleting just that fork. Indeed, matched vertices are
away from the free boundary. Thus Lemma~\ref{walking}\row{i} still
applies. Whenever we vary an exterior signing, we keep its charge, cost,
contact signs and contact freedom fixed. In particular the original
fork retains both phases.

\begin{lemma}\label{pathlemma}
Assume the contacts are passive and contacts of different owners are
nonadjacent.
\begin{enumerate}
\item Suppose the exterior is proper and some component meets different
owners. Among all paths joining contacts of different owners choose a
shortest one, with ends $p,h$. Reversing the path
changes the charge by $-\sg(p)-\sg(h)$. Apart from endpoint siblings,
the only possible extra contact adjacent to the path is a third contact
at the middle of a two-edge path.
\item Suppose there is an exterior match. Minimize its distance from
the contacts over the allowed exterior signings. Assume passivity holds
at the minimum and Lemma~\ref{walking}\row{i} holds there. For a shortest
path
\[
                  p=v_0,v_1,\ldots,v_{d-1}=u,v_d=t
\]
to a matched real vertex, $d\ge2$. Every matched neighbour of $u$ has a
free noncontact tip.
\end{enumerate}
\end{lemma}
\begin{proof}
For \row{i} all edges alternate, giving the charge formula. An internal
contact shortens the path. An extra contact next to an internal vertex
would shorten the path to one end, unless that vertex is the middle of
a path of length two. In particular a contact at distance two from $p$
has the same sign as $p$ and cannot be its sibling. In the exceptional
case all three contacts have the same sign $s$. One may flip the middle
and two of the contacts, changing charge by $-2s$ and guarding the third.

For \row{ii} passivity gives $d\ge2$, and the vertices before $t$ are
free. The tip of $t$ cannot be a contact by passivity. Suppose it is a
matched vertex $v$. Follow its other proper edge to $r$. If $r$ is
matched it must be the mate of $t$ by Lemma~\ref{walking}\row{i}.
Flip $t,v$. The two old agreements are replaced by $ut,vr$, since $r$
is free or has just been released. Neither recipient is a contact,
by minimality and passivity. The two flipped signs cancel. We have kept
all prescribed data and made $u$ matched, contrary to minimality.
The same reasoning applies to every matched neighbour of $u$.
\end{proof}

\key{Moves at a nearest match}
If $u$ has two matched neighbours that are not mates, flip both and $u$.
The charge increases by $2\sg(u)$. The predecessor and the two far tips
each receive an agreement. Otherwise reverse the path through one matched
neighbour. A second neighbour mated to it loses that mate and takes $u$.
Its other proper neighbour cannot be earlier on the path by shortestness.
The change is
\begin{equation}\label{pathcharge}
             \Delta Q=\begin{cases}0&d\text{ odd},\\
                                  -2\sg(p)&d\text{ even}.\end{cases}
\end{equation}
An extra contact, apart from an endpoint sibling, can touch the path
only at $v_1$. It has the sign $s$ of $p$. For $d\ge3$ one can instead
flip $p,v_1$ and this contact, changing charge by $-2s$. The next
vertex $v_2$ is a free noncontact. At $d=2$ this leaves the special
case of a free $u$ adjacent to two contacts and a matched vertex.

A free recipient cannot receive twice from a reversed path. Its two
neighbours on the path would have equal signs. Separation two gives a
square and larger even separation shortens the path. For a triple about
one vertex, a duplicate among equal-sign spares again gives a square.
A fixed tip is automatically distinct.

\section{A largest connected family of centres}\label{centres}

Fix a legal signing with $Q=-2s$ and $c=m-2$. Call a free real vertex
of sign $s$ a \emph{centre} if all three neighbours are matched and
their further proper tips are free in the whole graph. Call those
neighbours its arms.

Two arms of a centre cannot be mates. If they were, flip the centre,
one of the pair and the third arm. The three old signs sum to $-s$.
The unchanged arm takes the centre in place of its mate, and the moved
arms take distinct free tips. This gives balance. Thus deleting any
centre and its arms gives a fork. The three mates and the three proper
tips become six distinct free pins. We \emph{link} two centres if they
share an arm or if one arm of each forms a mate pair.

\begin{lemma}\label{start}
Some phase of a fork contains two linked centres.
\end{lemma}
\begin{proof}
Start with Lemma~\ref{star}. If there are matches in the exterior,
choose the exterior signing to minimize the distance from a pin to a
match, keeping the data of \secref{paths} fixed.

\key{An active pin}
Let $p$ have sign $s$ and choose the phase with centre of sign $s$.
The pin remains free. Its arm and every matched exterior neighbour have
free further tips by Lemma~\ref{walking}. If $p$ has activity one,
its spare is a passive pin of another row. That pin now matches its arm
and has a free further tip. Indeed every pin of sign $s$ remains free.
Thus $p$ is a second centre sharing an arm with the first.

\key{An edge between rows}
Suppose all pins are passive. If pins of different rows are adjacent,
flip both ends and give their arms the corresponding old pin signs.
Give the third arm the sign opposite its receiving pin, if any, and put
the centre opposite that arm. This balances unless both spares are pins
of the third row. If every such edge fails, each of its ends has two
neighbours on other rows. Following the edges gives an alternating cycle
whose row labels repeat with period three. Its length is divisible by
six and there are only six pins. These pins and the star exhaust all
degrees. Opposite positions on the cycle attach to the same arm, giving
$\Petersen$.

\key{No edge between rows}
If the exterior is proper, a component meets different rows.
Otherwise the three edges at the centre would all be bridges. Take a
shortest path as in Lemma~\ref{pathlemma}\row{i}. Flip it. For equal
endpoint signs $s$ choose arms of sign $s$. For opposite signs give
each endpoint arm the old sign of its pin and make the last arm and
centre opposite. This balances and protects any receiving siblings.
In the special case of a middle vertex with three pin neighbours of
sign $s$, keep the path unchanged and choose arms $s$. The middle
vertex is a second centre linked via the pin mates. Its further tips
are free by passivity and the absence of edges between rows.

If the exterior has a match, take the path of
Lemma~\ref{pathlemma}\row{ii}. At $d=2$, if $u$ has either two matched
neighbours or two pin neighbours, take arms $\sg(p)$. Then $u$ is a
second centre linked via $p$. Its further tips are free by passivity
and the lemma. For $d\ge3$ two matched neighbours that are not mates
give the triple flip at $u$ with no pin recipients. Choose the phase
of compensating charge. An extra pin at $v_1$ gives the shorter triple
flip with arms $\sg(p)$. In the remaining cases reverse the path.
By \eqref{pathcharge} use arms $\sg(p)$ for even $d$ and the zero-sum
filling at the starting arm for odd $d$.
\end{proof}

Complement if necessary. Among all legal signings with $Q=-2$ and
$c=m-2$, choose a largest connected component $K$ of the link graph
of positive centres. Put
\[
           x=|K|,\qquad U=K\cup N(K),\qquad F=G-U,
\]
retaining all fixed ends in $F$. By Lemma~\ref{start}, $x\ge2$.
The vertices of $U$ are the centres and their negative arms. An arm is
\emph{private} if it belongs to one centre and \emph{shared} if it
belongs to two. No arm can have more than two owners.

From now on \emph{free in $G$} refers to the signing before any deletion.
A \emph{port} is a contact of $U$. A negative port matches just one arm.
A positive port is a free tip. Thus every port is free in $F$. If we
keep $U$ fixed and vary the exterior as in \secref{paths}, all the old
centres and links survive. Maximality excludes any additional centre
linked to them.

\begin{lemma}\label{repeat}
Every positive port is passive in $F$. A positive port on more than one
arm meets exactly two arms, which are mates. Its remaining neighbour is
a nonport free in $G$.
\end{lemma}
\begin{proof}
Suppose $p$ meets arms $a,b$ of $C,D$. The owners differ since there
is no square. A third arm would make $p$ a linked centre. Let $t$ be
the remaining neighbour. If $t$ is free and $a,b$ are not mates,
flipping $p,a,b$ gains two in charge with free recipients $C,D,t$.
A free negative $t$ cannot be a port.

Suppose $t$ is matched. With a free further tip it makes $p$ a linked
centre. Otherwise $t$ continues properly to a matched positive vertex
$r$. Deleting the star at either $C$ or $D$ leaves the positive match
of $r$ intact. The tip rule at the pin $p$ forces $t$ to lose its
mate in both deletions. Its mate is therefore a shared arm $k$ distinct
from $a,b$. If $ab$ is present we have $H_7$ of Figure~\ref{fragments}.
The terminals $C,D,t$ have no further mutual edges since $C,D$ are
free and the third neighbour of $t$ is $r$.

Let $u$ be the other proper neighbour of $r$. If free, flip $p,a,b,t,r$,
gaining two with recipients $C,D,u$. If matched, follow to its proper
tip $w$. When $w$ is free or mated to $r$, flip $t,r,u$, gaining two
with recipients $p,w$, distinct by the absence of squares. Otherwise
$r,w$ are matched positive vertices that are not mates. The negative
$u$ cannot be an arm, since both its proper neighbours are matched.
Apply Lemma~\ref{walking}\row{i} to $r,u,w$ after either star deletion.
The mate of $u$ must be the same shared $k$, already taken by $t$.

Finally let $p$ meet just one arm, at $C$. In the exterior of that star,
positive free vertices are free in $G$. If $p$ were active, the first
case of Lemma~\ref{start} would make it a linked centre in the current
phase. This contradicts maximality and proves passivity in $F$ as well.
\end{proof}

\section{Two auxiliary configurations}\label{aux}
The following two bodies have the same twelve boundary incidences.
Each has three branches, with two children at each branch. Each child
owns a pair of opposite contacts, free after deletion of the body.
The twelve contacts are distinct. A child may be a real leaf, in
which case both contacts are fixed ends.

\begin{lemma}\label{auxlemma}
Neither of the following configurations can occur.
\begin{enumerate}
\item In a fork, opposite pins of the same row both have activity two.
\item With $x=2$, three distinct vertices of a triangle each support one
branch as above. The twelve-vertex body is induced and its exterior
has charge zero and cost $m-9$.
\end{enumerate}
\end{lemma}
\begin{proof}
We first show that the twelve contacts are passive. This will allow
us to finish both cases with the same path argument.

\key{The ten-vertex tree}
In \row{i} the matched neighbours of each pin are not mates, by
Lemma~\ref{walking}. Their free tips cannot be pins. Such a tip would
be active on a different row and opposite to one of the selected pins.
Take the common arm as root, its three neighbours as branches, and
their remaining neighbours as children. The children are the other two
original arms and the four matched neighbours. There are no edges
between children. Within a selected pair this follows from the mate
restriction, between opposite pairs from the tip rule. Both original
arms already have all incidences specified.

The four free tips are distinct by sign and the absence of squares.
The four released mates are distinct and differ from the free tips and
the four unused original pins by their previous matched status. Deleting
the tree removes four more agreements than deleting the original fork
and no further net charge. The exterior has cost $m-9$ and charge zero.

Make a fork at any branch, using the root and its two children as arms.
Give the remaining two branches opposite signs and their children the
signs opposite their parents. They add charge zero and four agreements.
In this fork the remaining branches are opposite pins on the root row,
each of activity two. Lemma~\ref{walking}\row{iv} forces passivity of
all four contacts at the chosen branch. Varying the branch proves
passivity everywhere, under every allowed exterior change.

Contacts at different branches cannot be adjacent. Otherwise put the
fork at the first branch and choose the sign of the other branch so
its child matches the second contact. This contradicts the preceding
restriction on the first contact. For an edge joining contacts of
different children of one branch, flip the ends. Their opposite-sign
spares receive the agreements. A spare contact must be a sibling, by
signs and the branch restriction. The pair test below gives balance.

\key{The twelve-vertex body}
In \row{ii} give the triangle two signs $s$ and one $-s$, the branches
the signs opposite their triangle neighbours, and each child the sign
opposite its branch. The body adds charge $2s$ and seven agreements.
The two branches opposite the majority are linked centres. After
complementation if necessary they form a full maximum pair. For each
contact choose a phase making its branch a centre of the contact's
own sign. The contact is now a positive port after normalization.
A matched exterior neighbour would remain matched after deletion of
the two stars, contrary to Lemma~\ref{repeat}. Again all contacts are
passive under every allowed exterior change.

\key{The boundary calculation}
Enumerate the $2^{10}$ or $2^{12}$ body words. Reject any word giving
a body vertex two agreements or giving a guarded contact an agreeing
seam. Unless specified separately, guard both a flipped contact and its
sibling. The suite \test{caps} verifies each row of Table~\ref{captable}.
Here a row of contacts means a pair on one child.

\begin{table}[htbp]
\caption{Required fillings of the two auxiliary bodies. The signs in
the middle column are measured before the change.}\label{captable}
\begin{center}\small
\begin{tabular}{@{}llr@{}}
\toprule
Body & Change at the contacts & Charge\\
\midrule
Both & Flip one of old sign $s$ & $0$ and $2s$\\
Both & Flip two in different rows of old signs $s,t$ & $s+t$\\
Tree & Keep all signs, guard one of sign $s$ & $2s$\\
Tree & Flip two or three of common old sign $s$ & $4s$\\
Triangle & From three of sign $s$, flip some two, also guard the third & $2s$\\
\bottomrule
\end{tabular}
\end{center}
\end{table}

For the triangle body we must also handle an edge joining contacts in
different rows. Flip both ends and guard them and any contact spares.
Order the ends $i,j$ positive first. Each spare is one of five other
contacts of the opposite sign or an ordinary vertex. Of $30\cdot6^2$
tests for charge zero, 240 fail. In every failure both spares are
contacts on rows different from those of their respective neighbours.

If every such edge fails, each nontrivial component of these edges is
therefore a cycle. Generate the alternating contact sequences in cyclic
order, up to rotation and reversal, requiring every four consecutive
terms to give a failed central edge. For lengths $6,8,10,12$ the
respective counts are $112,18,0,32$. Try each consecutive triple on
each cycle. Flip it, count the new agreements on the cycle, guard each
contact receiving one and ask for twice the old sum on the triple.
Some triple works in every case. Both exterior edges of every cycle
vertex lie on the cycle, so there is no further neighbour to check.

\key{The completion}
If the exterior is proper, some component joins contacts of different
children. Otherwise both child edges at any branch would be bridges.
Use Lemma~\ref{pathlemma}\row{i} and the pair test. At a three-contact
middle use the triple test for the triangle body. For the tree flip all
three contacts and the middle, whose old sum is $2s$, and use charge $4s$.

Otherwise take a nearest match. A path with no extra contact uses the
single flip test, also when a mated neighbour is omitted. For an extra
contact at $v_1$ with $d>2$, use the short triple and the pair test.
For two matched neighbours of $u$ that are not mates and $d>2$, flip
the triple about $u$ and use a phase of compensating charge.

At $d=2$ with two matched neighbours, the tree uses the fixed guard at
$p$ if they are not mates and the path if they are mates. With two
contacts $p,h$ at $u$ and one matched neighbour $t$, flip $p,h,u,t$.
Their old sum is $2\sg(p)$. The spares at $p,h$ and the far tip at $t$
are distinct by the absence of squares. Use the tree's two-contact
test for charge $4\sg(p)$.

For the triangle body in either special case at $d=2$, include the
one or two contact branches among the two selected centres. Make the
corresponding children match their contacts of sign $s=\sg(p)$. Then
$u$ has three matched neighbours of sign $s$ with free further tips.
The spare of a contact is ordinary or a sibling with proper seam. Thus
$u$ is a third linked centre after normalization, or a mated pair of
arms gives balance. Both conclusions are impossible.
\end{proof}

\section{Local changes when contacts coincide}\label{local}

Counting the agreements on a cut suffices for a cost calculation.
Legality asks a finer question. If two seams end at the same vertex,
they share its allowance of one agreement. We describe the finite test
used in Sections~\ref{negative} and~\ref{end}.

\subsection{The incidence calculation}
Specify the internal edges of a body, its positive vertices and its free
vertices. Every other body vertex is matched. From the required agreeing
degree at $v$ subtract the internal agreeing degree. Supply that many
like-signed exterior incidences and fill the remaining degree with
opposite signs. An opposite-sign neighbour is free in $G$ unless the case
specifies possible mates for it inside the body. Thus each contact is
free after deletion.

Partition the incidences into contact blocks. The following rules
describe the enumeration in the suite \test{patches}.
\begin{enumerate}
\item Each block has at most three incidences, a single exterior sign
and distinct owners. At most one incidence can be an old agreement.
If there is one, its owner must be an allowed mate in every role of
that contact.
\item Discard a square in the graph of body edges and incidences.
Whenever Lemma~\ref{repeat} applies to specified arms, a positive tip
repeated at those arms must meet exactly two of them, themselves mates.
We impose this restriction only when the tip cannot be a third centre.
\item For every remaining partition enumerate words $b$ with one more
positive vertex than the old word. Write $I(v)$ for the internal
neighbours of $v$, and identify a block $H$ of sign $s_H$ with its
owners. The exact acceptance conditions are
\begin{align}
 \sum_{w\in I(v)}\inc{b_v=b_w}
 +\sum_{H\ni v}\inc{b_v=s_H}&\le1
                     &&\text{for every body vertex }v,\label{inside}\\
 \sum_{v\in H}\inc{b_v=s_H}&\le1
                     &&\text{for every contact block }H.\label{outside}
\end{align}
\end{enumerate}
A fixed end occurs as a singleton. Additional edges between contacts
can only restrict the possibilities, since all contacts are free after
deletion and retain their signs. A successful word changes the total
charge from $-2$ to zero.

For two stars use $C$ with arms $A,B,J$ and $D$ with arms $L,M$ and
either a common arm or $R$. At most one arm can be common. The routine
\texttt{pairs} adds every partial matching between the available arms
of the two stars. In the disjoint case it requires at least one match.
We may permute the labels at $D$. Other centres may occur as outside
tips. Table~\ref{localcounts} records the counts after the restrictions
of the individual cases. Every retained partition admits a word.

\begin{table}[htbp]
\caption{Local replacement tests. There are 94 labelled bodies and
602 contact partitions. The case names are also used in the certificates.}
\label{localcounts}
\begin{center}\small
\begin{tabular}{@{}lrr@{\qquad}lrr@{}}
\toprule
Case & Bodies & Partitions & Case & Bodies & Partitions\\\midrule
\test{two}&6&32&\test{ordinary}&17&141\\
\test{chain-free}&1&6&\test{two unique}&40&254\\
\test{chain-matched-J}&1&5&\test{repeated predecessor}&8&19\\
\test{chain-matched-B}&2&10&\test{two repeated}&2&3\\
\test{chain-two-stars}&3&27&\test{proper three}&1&1\\
\test{triangle-centre}&4&23&\test{proper shared}&1&4\\
\test{triangle-tip}&7&73&\test{proper repeated}&1&4\\
\bottomrule
\end{tabular}
\end{center}
\end{table}

\begin{example}\label{sample}
In case \test{triangle-tip}, take centre edges $CA,CB,CJ,DA,DL,DM$ and
the additional edges $Aq,Br,Bs,qr,qt,rs$. In order $ABCDJLMqrst$ the
old word is $00110000101$. At each of $J,L,M,t$ the two unused
incidences have opposite exterior signs. The remaining incidence at
$s$ has a positive exterior sign.

With distinct contacts, $00100111010$ works. Its internal agreements
are $AD,Br$, and its agreeing seams leave $J,L,M,s,t$. Now let $L$ and
$s$ have the same positive contact. The two seams at that contact
violate \eqref{outside}. The word $00100111100$ has internal agreements
$AD,Bs,qr$ and agreeing seams only at $J,L,M,t$. It gives the common
contact load one. Both replacements increase the number of positive
vertices from four to five. These are records 104 and 106 in
\texttt{witnesses.jsonl}.
\end{example}

\section{Negative ports and adjacent contacts}\label{negative}

We prove the boundary property needed for the final recolouring.
For clarity we state here the one configuration whose exclusion takes
a separate argument. Its drawing is Figure~\ref{seedfig}.

\begin{lemma}[Strip lemma]\label{striplemma}
Suppose a legal signing has charge $2$ and cost $m-2$. It cannot contain
an induced body with vertex order $0,\ldots,9$, word $0111100101$ and
edges
\[
           01,\ 02,\ 03,\ 14,\ 25,\ 36,\ 37,\ 46,\ 57,\ 48,\ 59
\]
whose eight contacts are distinct and free after deletion, with owners
$(8,8,6,1)$ and $(9,9,2,7)$ and signs $(-,+,+,-)$ in each list.
\end{lemma}

The proof in \secref{strip} uses the fork restrictions and the path
argument of \secref{fork}. It does not use the next proposition.

\begin{proposition}\label{passive}
Every port is passive in $F$. Two adjacent ports are siblings, and
each has a spare that is a free nonport. These conclusions persist
under the allowed exterior changes.
\end{proposition}
\begin{proof}
By Lemma~\ref{repeat} it remains to consider a negative port $q$
matched to arm $A$ at $C$. Delete $C$ and its arms $A,B,J$ to obtain
a fork exterior $E$. Positive matched neighbours of $q$ stay matched
in $E$, and a positive vertex free in $E$ is free in $G$.

\key{Two matched neighbours}
Suppose $q$ has matched neighbours $t,u$. They cannot be mates by
Lemma~\ref{walking}. Any centre not owning $A$ would leave the proper
path $t,q,u$ matched in its fork exterior. Hence $x=2$ and $C,D$ share
$A$. Without another link, $D,q$ are pins of activity two on the same
row of $E$, contrary to Lemma~\ref{auxlemma}\row{i}. Otherwise use
\test{two} with edges $Aq,qt,qu$ and every nonempty cross matching.
The tips of $t,u$ are free in $E$ and so may have old mates only in
$\{A,B,J\}$. The repeated-tip restriction applies since the component
has just two centres. This excludes two matched neighbours at any
negative port.

\key{One matched neighbour}
Let $t$ be the only matched neighbour of $q$. By
Lemma~\ref{walking}\row{iii} the spare is a passive positive pin $r$
at another arm $B$. Thus $C,A,q,r,B$ form a pentagon. The vertex $r$
cannot be a centre, since $q$ has the matched further neighbour $t$.
Consequently $B$ is private to $C$. Write $s$ for the remaining
neighbour of $r$. It is negative and free in $E$. It is real because
$r$ already has two real neighbours.

Let $f$ be the far tip of $t$, free in $E$. It cannot be an arm of $U$
because its proper neighbour $t$ is matched. If it is matched in $G$,
it is a negative port. Its other proper neighbour $g$ is free in $G$
by the two-neighbour case at $f$. Flip $q,t,f$. Their old sum is $-1$,
and the only new agreements are $qr,fg$, with $r\ne g$ by the absence
of squares. Hence we may assume $f$ is free in $G$. In particular
$f\ne s$, since otherwise $q,r,s,t$ form a square.

The common edges beyond the star are
\[
                            Aq,\quad qr,\quad Br,\quad qt.
\]
The negative vertex $s$ cannot be a pin at $A$, since $q$ is already
the negative pin there. This leaves three cases.

\smallskip\noindent
\emph{Case \row{i}. The vertex $s$ is a pin at $J$.}
It cannot be an arm of $U$, since a repeated tip $r$ would require
$s$ to be mated to $B$. Let $w$ be the other proper neighbour of $s$.
For free $w$ use \test{chain-free}, adding $rs,Js$ and leaving $w$
as a contact. For $w$ mated to $t$ add $sw,tw$ as well and use
\test{chain-matched-J}.

Otherwise $w$ is matched with free tip in $E$. A centre owning neither
$A$ nor $J$ leaves $t,q,r,s,w$ as the forbidden five-vertex path of
Lemma~\ref{walking}\row{i}. Indeed $q,s$ retain their mates and $r$
has only the private incidence at $B$ among arms, so it is not a pin
there. Thus some other centre shares $A$ or $J$. Exchange the ends
of the path if necessary and let $D$ share $A$. Use
\test{chain-two-stars} with $rs,Js,sw$ and any optional match from
$B$ to $L$ or $M$. Both far tips are allowed old mates in $\{A,B,J\}$.

\smallskip\noindent
\emph{Case \row{ii}. The vertex $s$ is a pin at $B$.}
A triangle now meets the pentagon. Retain the edges $rs,Bs$. If the
other proper neighbour $w$ of $s$ is matched, add $sw$ and allow
either presence or absence of $tw$. Use \test{chain-matched-B}, again
permitting the far tips old mates at $A,B,J$.

Suppose $w$ is free. If it is a centre, put $D=w$. It owns $s$ and is
linked via $Bs$. It cannot share $A$, since $C,q,D,B,r,s,A$ would give
$H_7$ in the order of Lemma~\ref{forbidden}. The terminals have no
further mutual edges. Indeed $C,D$ are free positive vertices and $q$
already has neighbours $A,r,t$. The centre $D$ may share $J$ or have
two other arms, with a possible match from $J$ to one of them. Use
\test{triangle-centre}.

If $w$ is free and is not a centre, choose a linked $D$, preferring
any overlap. It can share $A$ or $J$ or have a matching link through
$J$. Use \test{triangle-tip} with $w$ as an outside contact. In the
disjoint case $A,J$ are private by our choice. A repeated positive tip
across the stars cannot be a third centre, so Lemma~\ref{repeat} applies.
In both free cases the preceding repair at $f$ ensures that no old mate
allowance is needed for $f$.

\smallskip\noindent
\emph{Case \row{iii}. The vertex $s$ is not a pin.}
It is free in $G$ and $r$ meets only $B$ among the arms of $U$ by
Lemma~\ref{repeat}. Choose a linked $D$, in order of preference
\begin{enumerate}[label=\textup{(\Roman*)}]
\item sharing $A$,
\item sharing $J$,
\item joined by a matching link at $B$,
\item joined only by a matching link at $J$.
\end{enumerate}
The test \test{ordinary} keeps $s,f$ outside as free contacts. It covers
a shared $A$ with all links, a shared $J$ without a $B$ link, and
disjoint stars with a $B$ link. To see that the internal edges are
exhausted, recall that the free centres have exactly their named
neighbours. An arm has two free positive neighbours and one mate.
The vertex $t$ has just $q$, a positive mate and its negative tip.
Thus any further incidence would be an arm match or an overlap.

Two possibilities remain. If the stars are disjoint with only $JL$
linking them, $J$ is private. Flip $q,t,r,B$. The three old matches
at $q,t,B$ are replaced by $tf,rs,BC$. This preserves charge and cost
and leaves $D$ a centre. Its free tips cannot be $C$ by disjointness,
$r$ by privacy of $B$, or $t$ since $t$ was matched. In the new fork
at $D$ the negative pin $J$ has matched neighbour $C$, with far tip
$A$ free there. Its spare is its old positive tip and is free. If
that spare is a pin of $D$, it originally met $J$ and a $D$ arm.
Since $J$ was private, this was a repeated port. The other arm must
have been $L$. This makes the spare the sibling of $J$, contrary to
Lemma~\ref{walking}\row{iii}. A nonpin spare is equally impossible.

In the last possibility the stars share $J$ and $BL$ is a match.
In the order
\[
                       C,A,J,B,q,D,r,L,t,M
\]
the body is precisely that of Lemma~\ref{striplemma} after
complementation. To verify the boundary, a duplicate among the free
positive tips of $A,L,M$ would involve $A$ and one of the others.
No centre shares $A$ by priority, so Lemma~\ref{repeat} would force a
match with $A$, already mated to $q$. The positive mate of $t$ was
matched, hence distinct. The negative mates at $J,M$ are distinct
and differ from the free $s,f$. The edge $JM$ is forbidden at centre
$D$. Thus the eight contacts are distinct and free after deletion.
The body has charge $-2$ before complementation. The strip lemma
excludes this last case.

\key{Edges between ports}
We have proved passivity in $F$. An edge between ports has a positive
end $h$ and a negative end $q$. By Lemma~\ref{repeat}, $h$ meets one
arm $B$. If its other exterior neighbour were a negative port too, all
its neighbours would be matched with free further tips by passivity.
This would make $h$ a linked centre. Hence this spare is a free nonport.

If $q$ is not mated to $B$, flip $B,h,q$ of old sum $-1$. The recipients
are the owner centre of $B$, the spare of $h$ and the positive spare of
$q$. They are free and distinct. Thus the ports must be siblings. The
pairs are disjoint and each spare is a free nonport. The proof used
only the preserved data and maximality, so it applies after every
allowed exterior change.
\end{proof}

\section{Completion at a passive boundary}\label{end}

Assume Lemma~\ref{striplemma} for the moment. By
Proposition~\ref{passive}, Lemma~\ref{pathlemma} applies to $F$ whenever
$F$ has a match. If it has none, a degree count almost determines $U$.

\subsection{A proper exterior}
Let $\ell$ be the number of distinct arms, $o$ the number of shared
arms and $j$ the number of mate pairs among arms. Each arm has two
proper neighbours and belongs to at most two centres. Hence
$\ell=3x-o$. No two centres share two arms.

We have $Q(F)=\ell-x-2$. In a proper exterior the signed sum of the
boundary incidences is $3Q(F)$, since the contributions at the ends
of every internal edge cancel. A real leaf retained in $F$ would have
a fixed agreement. Fixed contacts at a deleted leaf occur in opposite
pairs and contribute zero. There are $3x-2o$ positive and $\ell-2j$
negative boundary incidences. Consequently
\[
  3(\ell-x-2)=(3x-2o)-(\ell-2j),
        \qquad j=\ell-3,\qquad \frac{3x}{2}\le\ell\le6.
\]
The last bounds use $2j\le\ell$ and the fact that an arm has at most
two owners. Recall that $x\ge2$.

\begin{enumerate}
\item For $x=4$ the six arms correspond to all centre pairs and mates
correspond to disjoint pairs. There are no remaining incidences.
Send centre $i$ to $\{i,5\}$ and arm $ij$ to
$\{1,2,3,4\}\setminus\{i,j\}$. Adjacency is disjointness of two-sets,
so $G\cong\Petersen$.
\item For $x=3$ there are three shared and three private arms. Each
shared arm mates with the private one at the remaining centre. This is
\test{proper three}.
\item For $x=2$ with a common arm, the four private arms mate across in
pairs. Use \test{proper shared}. In both this and the preceding test
maximality prevents a positive tip from being an additional centre.
\item For $x=2$ with disjoint triples of arms, the arms are matched
across, say $a_i b_i$ for $1\le i\le3$ at $C,D$. A repeated positive
port belongs to such a pair. The test \test{proper repeated} includes
one such port in the body with its free negative spare. The other
pairs may also have repeated contacts.
\end{enumerate}

It remains to consider \row{iv} with six distinct ports. Each exterior
component has three times its charge equal to its number of ports.
If none meets both sides, reverse the components on the $C$ side.
Their total charge was one. Use $C^-$ with positive arms and $D^+$
with negative arms. This balances.

Otherwise take a shortest exterior path between sides, preferring
unequal endpoint indices in a tie. Its sum is one. Flip it. The only
extra ports which can touch it are adjacent to the first interior
vertex from their own side, by shortestness. Ordinary recipients are
distinct by the path argument. For unequal indices $i,j$ make
$C,D,a_i,b_j$ positive and all other arms negative. The selected arms
have proper seams and proper partner edges.

If all shortest pairs have equal indices, there is no extra port on
the path, since it would give an equally short unequal pair. Relabel
the indices so the endpoints have index one. Make just
$a_1,a_3,b_1,b_2$ positive in the body. The agreeing edges at the body
are $Ca_2,Db_3,a_1b_1$ and the seams of $a_3,b_2$. In either case
both the body and the exterior now balance.

\subsection{A nearest exterior match}
Keep $U$ fixed and take a minimizing signing and a shortest path as in
Lemma~\ref{pathlemma}\row{ii}. Proposition~\ref{passive} gives passivity
at the minimum. Deleting any one centre star in $U$ gives the required
rule for three matched vertices.

\key{Two matched neighbours of $u$ that are not mates}
Write them as $t,w$. If $u$ is positive, flipping $u,t,w$ gains two
when the predecessor is a nonport. If that predecessor is a negative
port, it is matched to its arm. Then $u$ is a new linked centre,
since all three further tips are free by passivity and the choice of
path.

If $u$ is negative, the same flip loses two. Reverse one centre and
its arms as well, gaining four. When the predecessor is a port, choose
a centre with no arm incident to it, so its received agreement is the
only one there. The other recipients of the triple are nonports.
Those of the star are free and distinct by the fork property.

This choice is impossible only when $x=2$ and $d=2$, with repeated $p$ on
mated arms $A,L$ at $C,D$. If there is a shared arm or another cross
match, use \test{repeated predecessor} on the two stars with
$Ap,Lp,pu,ut,uw$. The tips of $t,w$ are free nonports and their mates
are distinct.

Otherwise $A,L,p$ form a triangle with branches $C,D,u$. The four
other centre arms have distinct free positive tips, since a repetition
requires another cross match. Their four mates are distinct. The two
positive mates at $t,w$ differ from those free tips, and their negative
tips are distinct nonports. No further edge can join these sites since
a centre arm has only free proper neighbours. The twelve-vertex body
has charge $-2$ and removes seven agreements. This contradicts
Lemma~\ref{auxlemma}\row{ii}.

\key{Reversing the path}
This includes two mated neighbours at $u$ by omitting one. First
suppose no extra port touches $v_1$. Choose a centre $C$ whose arm
meets $p$ and use its fork. Flip the path and take arms $\sg(p)$ for
even $d$, or the zero-sum filling at the starting arm for odd $d$.
In both cases the affected row has proper seams, protecting a receiving
sibling. If $p$ was repeated, its other arm loses its old mate when
the selected arm changes and takes the now negative $p$. That port
has no exterior spare and takes just one agreement.

An extra positive port $h$ at $v_1$ is harmless if the selected centre
does not own it. Its seams remain proper and it takes only $v_1$.
Either of $p,h$ can serve as the starting port.

If $p,h$ at $v_1$ are negative and $d>2$, flip $p,v_1,h$. The two old
arm matches are released, their positive spares are free in $G$, and
the third recipient $v_2$ is a free nonport. This gains two. For $d=2$
the vertex $v_1$ is an additional linked centre through the matches of
$p,h$.

Thus it remains to consider positive ports $p,h$ with identical sets
of owner centres. Take a common owner $C$ with arms $A,B$ at $p,h$.
If $d>2$, flip $p,v_1,h$ and the star at $C$. The charge gain is two.
A receiving negative sibling loses its old arm match, and each other
arm at a repeated port loses its old mate before taking the flipped
port. The free tip of $J$ is distinct from $p,h$ and from the nonport
$v_2$. All other recipients are distinct by the absence of squares.

For $d=2$ the additional edges are $Ap,Bh,pu,hu,ut$. The tip of $t$
is a free nonport. There are two possibilities.
\begin{enumerate}
\item If both ports are unique, choose any linked $D$. It can share
only $J$ or have disjoint arms. Use \test{two unique}, allowing every
cross matching. A negative spare at $p$ or $h$ can have an old match
only with $A$ or $B$, respectively, by Proposition~\ref{passive}.
\item If both ports are repeated, the second centre $D$ has arms
$L,M$ with $AL,BM$ matched and edges $Lp,Mh$. A shared $J$ or a
further $JR$ match gives \test{two repeated}. Without either, the
nine vertices $C,D,u,A,B,L,M,p,h$ induce $H_9$. Indeed the third
neighbours of $C,D$ are distinct unused arms and that of $u$ is
the matched positive $t$. This contradicts Lemma~\ref{forbidden}.
\end{enumerate}
This proves Theorem~\ref{main} subject only to the strip lemma.

\section{The strip of pentagons}\label{strip}

We now prove Lemma~\ref{striplemma}. Only the restrictions of
\secref{fork} and the absence of squares are needed. We use the strip
construction of Liu \cite[\S5]{L}. The key calculation compares two
successive powers of a finite relation. It allows a recolouring on a
short strip to be extended while keeping both end conditions and the
charge correction fixed.

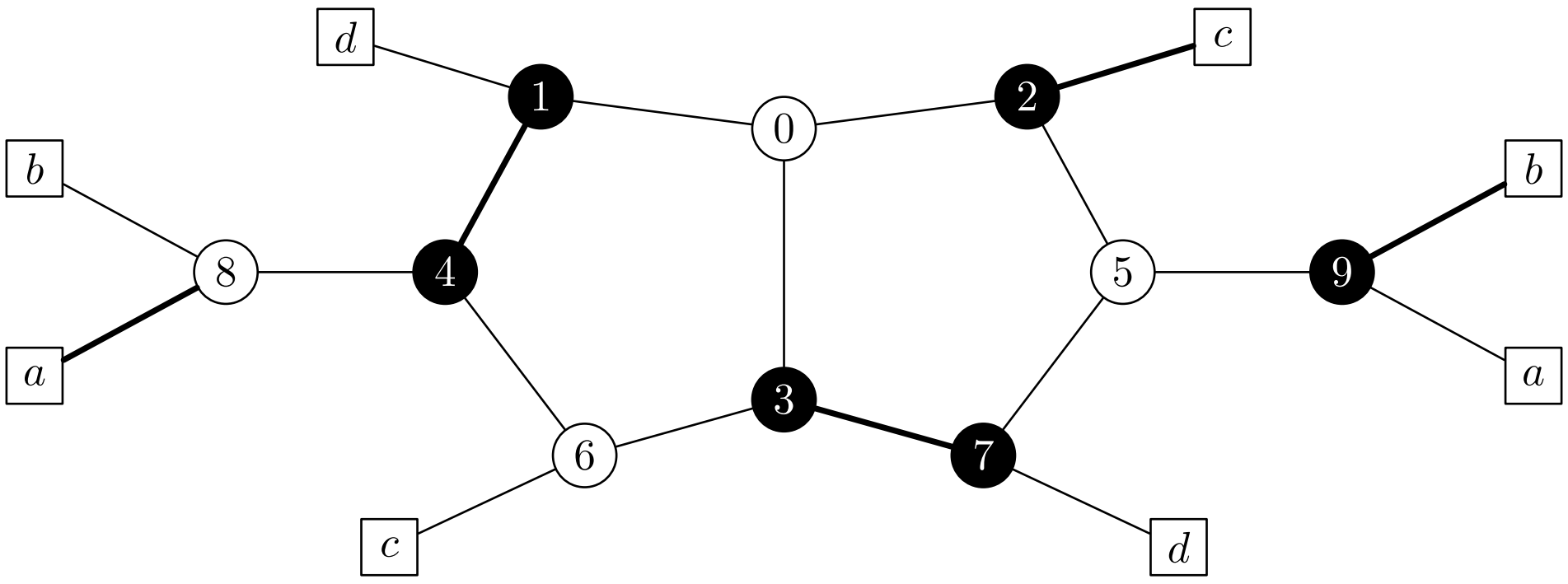
\begin{figure}[htbp]
\centering
\begin{tikzpicture}[graph,x=.32mm,y=.32mm]
\foreach \v/\x/\y in {0/200/105,5/285/69,6/150/23,8/60/69}
  \node[site] (u\v) at (\x,\y) {$\v$};
\foreach \v/\x/\y in {1/139/113,2/261/113,3/200/37,4/115/69,7/250/23,9/340/69}
  \node[site,dark] (u\v) at (\x,\y) {$\v$};
\foreach \v/\s/\x/\y in {la/a/12/43,lb/b/12/95,lc/c/101/0,ld/d/90/128,
                         ra/a/388/43,rb/b/388/95,rc/c/310/128,rd/d/299/0}
  \node[contact] (\v) at (\x,\y) {$\s$};
\draw (u4)--(u6)--(u3)--(u0)--(u1) (u0)--(u2)--(u5)--(u7)
      (u8)--(u4) (u5)--(u9) (lb)--(u8) (lc)--(u6) (ld)--(u1)
      (ra)--(u9) (rd)--(u7);
\draw[same] (u1)--(u4) (u3)--(u7) (la)--(u8) (rb)--(u9) (rc)--(u2);
\end{tikzpicture}
\caption{The initial body of the strip. Circles are positive in black
and negative in white. Heavy edges are agreements. At either end the
square contacts $a,b,c,d$ have signs $-,+,+,-$, respectively.}
\label{seedfig}
\end{figure}

\subsection{The initial body and one extension}
The word $0111100101$ in Figure~\ref{seedfig} has six positive sites.
The body has charge two, the exterior charge zero. The total cost is
$c_0=m-2$. Reversing $0,1,2,3$ gives the other phase of a fork. Its
pins are $4,d$ on the left, $5,c$ on the right, and $6,7$.

Number the current contact slots $0,\ldots,7$ in the two end orders
$a,b,c,d$, using these indices separately from the body labels.
The initial owner lists are $(8,8,6,1)$ and $(9,9,2,7)$. Each extension
leaves one further negative contact, with its own owner. We call such
a slot \emph{retired}.

Suppose that at one end $a$ is adjacent to $c$ and also to a matched
positive vertex $M$ whose far tip is a free noncontact. Write
$V=a$, $J=c$ and let $X,Y$ be the respective old owners of $a,c$.
Absorb $V,J,M$ into the body. The new internal edges are
\[
                        XV,\quad YJ,\quad VJ,\quad VM .
\]
The boundary at that end changes as follows.
\[
\begin{array}{c@{\quad}lcc}
\text{slot}&\text{contact}&\text{owner}&\text{sign}\\ \hline
a&\text{proper tip of }M&M&-\\
b&\text{mate of }M&M&+\\
c&\text{old }b&X&+\\
d&\text{remaining neighbour of }J&J&-\\
\text{retired}&\text{old }d&\text{unchanged}&-
\end{array}
\]
The old owners $X,Y$ are joined by a two-edge path within the old body,
initially through $4$ or $5$. The next pair is joined through $V$.
Thus every step adds a pentagon. We will prove that the new contacts
are distinct and free after deletion, or else a bisection already exists.

After $n$ extensions the unchanged exterior has charge $-n$, since
each absorbed triple has charge one. If an exterior change has charge
increment $-h$, the body must supply $n+h$. The two continuing phases
have total charge $\pm2$. Exterior changes used in choosing a nearest
match preserve charge, cost, signed contacts and their freedom. We may
choose a new minimizer at every length.

\subsection{The transfer calculation}\label{transfer}
At a boundary slot store $q=2b+e$, where $b$ is the sign bit and
$e\in\{0,1\}$ is the remaining capacity for agreements. An unchanged
end has codes $(1,3,3,1)$ and a retired contact has code 1. Guarding
sets the capacity to zero. A legal word on the body gives every body
vertex at most one agreement and makes each guarded seam proper. If a
contact occurs twice we shall guard both occurrences.

The routine \texttt{seed\_table} enumerates the $2^{10}$ assignments of
the original ten vertices. For each assignment it lists the compatible
boundary codes and records half the body charge. The two ends are
tested together. Exactly $18\,104$ of the $4^8$ words admit no assignment.

For an outer end word $(a,b,c,d)$ of codes and the retired code $r$,
take bits $v,j,z$ on $V,J,M$. Write $\bar q=\lfloor q/2\rfloor$ and let
brackets denote truth indicators. The loads already visible are
\begin{align*}
 D_V&=[v=j]+[v=z],\\
 D_J&=[j=v]+[j=\bar d],\\
 D_M&=[z=v]+[z=\bar a]+[z=\bar b].
\end{align*}
Reject loads over one and any like-signed seam at $a,b,d$ with even
code. Passing inwards gives the old end word and a weight
\begin{equation}\label{transferstep}
 \big(2v+1-D_V,\ c,\ 2j+1-D_J,\ r\big),
       \qquad \delta=v+j+z-2 .
\end{equation}
This transmits the remaining capacities at $V,J$ to their old owners.
The three new signs sum to $1+2\delta$. Hence a request succeeds
precisely when the seed half-charge plus the two sums of weights equals
$h/2$. Every weight is nonpositive, since three ones overload $V$.
For $h\in\{-2,0,2\}$ even the maximum possible seed half-charge of five
cannot offset a loss greater than six on one side.

\begin{lemma}\label{padding}
In any given request, mark every retired slot used by any of its
alternatives. A successful filling with each unmarked run truncated to
length seven gives a successful filling at the original lengths.
\end{lemma}
\begin{proof}
Let $T$ contain the triples of outer word, inner word and weight in
\eqref{transferstep} for $r=1$. Compose by matching the intermediate
word and adding weights. From all $4^4$ outer words try the eight bit
triples at each step. The routine \texttt{check\_powers} verifies
\[
       |T|=416,\quad |T^7|=7012,\quad |T^8|=8672,
       \qquad T^7\subseteq T^8 .
\]
The inclusion uses all weights before any truncation. Composition now
gives $T^k\subseteq T^{k+1}$ for every $k\ge7$. Insert one unmarked
step at a time. Both boundary words and the weight of the run are
unchanged, so the chosen alternative still works.
\end{proof}

For $j$ marked slots, read inwards on the left and then inwards on
the right. Choose a division between the two sides. There are $j+2$
unmarked runs, with lengths from zero to seven, giving
$(j+1)8^{j+2}$ placements. No test below needs more than three marked
retired slots. The inclusion in Lemma~\ref{padding} is used only in
the direction proved.

\begin{table}[htbp]
\caption{Basic requests for the strip. A choice means that at least one
alternative must work at each placement. Both targets in the first
row are required.}\label{requests}
\begin{center}\small
\begin{tabular}{@{}lllr r@{}}
\toprule
Selection & Flip & Guard & $h$ & Tests\\\midrule
$i$ & $i$ & $i$ & $0$ and $2s$ & 1536\\
$i$ & none & $i$ & $2s$ & 1536\\
$i,j$ with different owners & both & both & $s+t$ & 22144\\
$i,j$ of sign $s$ & either & both & $2s$ & 17152\\
$i$ and $0$--$2$ others of sign $s$ & $i$ & others & $-2s$ & 596480\\
Three of sign $s$ & some two & all three & $2s$ & 186880\\
Ordered $i,j$ of sign $s$ & $i$ & both & $0$ & 34304\\
\bottomrule
\end{tabular}
\end{center}
\end{table}

Table~\ref{requests} lists the first tests in the suite \test{strip}.
The slots named in a row are distinct. A guard set includes the flipped
contacts only when indicated. The signs $s,t$ are those of $i,j$ before
the move. Every row passes. Subsequent requests use the same predicate.
The computation may test choices which cannot arise in a graph.
In particular no fixed end is ever flipped in the argument. An unused
fixed pair is mixed with capacity one on each end, as required at a leaf.

\Needspace{8\baselineskip}
\subsection{A restriction at every new contact}
\begin{lemma}\label{born}
At each stage a contact in the exterior cannot begin a proper path
$p,u,v$ with $u,v$ both matched.
\end{lemma}
\begin{proof}
For the original eight slots and the three new slots on each of the
first two left extensions, attach $p,u,v$ as moving vertices of bits
$b,1-b,b$ on that seam. The other fixed incidences at $p,u,v,v$ have
bits $1-b,1-b,b,1-b$. They are forced by external freedom and the
matches. The two matched vertices cannot touch the body since contacts
are free. The routine \texttt{births} in the suite \test{walks} finds
a walk below $m$ reversing just the original fork. In dimensions 13,
16 and 19 the respective shortest lengths in slot order, with new
slots $a,b,d$, are
\[
 (10,14,16,10,14,10,10,16),\qquad(14,10,18),\qquad(18,10,24).
\]
Fixed incidences count as edges, so coincidences of their other ends
do not affect cost. This contradicts \eqref{barrier}.

For every right extension and from the third left extension onward,
the old $X,Y$ are positive. On the left their first two sign pairs
are $(-,-),(+,-)$, and on the right the first is $(+,+)$. The free
negative $V$ then has positive matched neighbours $X,J,M$ with
respective mates the old $b$, $Y$, and the new $b$. Their proper tips
are the preceding $V$ (or site 5 for the first right extension), the
new $d$ and the new $a$.

The preceding $V$ is free since its two new neighbours were positive
and its old $X$ positive. This holds from the second left extension and
immediately on the right. Site 5 is initially free. The three arms are
distinct and are not mated to each other. Their free tips are distinct
by the absence of squares. This gives another fork by the charge and
cost count at a centre. Apply Lemma~\ref{walking}\row{ii} to its newly
exposed pins. The surviving $c$ is the previous $b$, so the earlier
restriction applies to it.

We justify using these arguments after further extensions. Until
absorbed, a contact keeps its sign and has no agreement except possibly
on its single old seam. Once absorbed, its neighbours are in the body
or at contacts whose signs are prescribed. Thus the incident signs at
the pins of each earlier fork are preserved, and reversing that fork
still gives an opposite sink of cost $c_0$. An early left test can
ignore right growth since the original right contacts have kept
their signs and freedom on removing the tested body. At a later
violation the two matched vertices lie outside the current body and
are not contacts. They can be used in the original cost walk without
any additional moving incidences. This proves the restriction for
every surviving contact, including retired ones.
\end{proof}

\subsection{Active contacts force an extension}\label{active}
All statuses in this subsection are measured in the current exterior.
Lemma~\ref{born} says that the far tip of each matched neighbour of a
contact is free.

\key{Two matched neighbours}
If they are not mates, flip contact $i$ and both neighbours. The exterior
charge changes by $2s$ and $i$ stays free. Guard those of the two
distinct same-sign tips which are contacts. The fifth row of
Table~\ref{requests} applies. If the neighbours are mates, flip $i$
and one of them. The other loses its mate and takes $i$. The new tip
and the omitted neighbour have opposite signs. Guard $i$ and the tip
if a contact, using the last or the first row at $h=0$.

\key{A matched site shared by $i,j$}
The two contacts have equal sign $s$. Their free spares are distinct
by the absence of squares. Write $z,y$ for those spares if contacts
on different owners from $i,j$, respectively, omitting them otherwise.
Guarding a flipped contact protects its sibling. Each alternative
below also flips the matched site.
\[
\begin{array}{ccc}
\text{contacts flipped}&\text{guards}&h\\ \hline
i&i,j,z&0\\
j&i,j,y&0\\
i,j&i,j,z,y&2s
\end{array}
\]
Each of the first two moves gives an agreement at the unflipped contact and one
at the spare of the flipped one. The last gives one at each spare.
The old mate is released in all cases. All $551\,808$ tests pass, with
$3072$ needing the last option.

\key{A private matched site}
The remaining possibility is a contact $i$ whose only matched neighbour
has a free noncontact as its far tip. Flip the two, guard $i$ and any
different-owner contact spare $z$, and use $h=0$. The spare and far tip
have opposite signs. Among $11\,520$ tests the only failures are
\[
                   (i,z)=(0,2),\ (1,3),\ (4,6),\ (5,7)
\]
with 64 placements each. Every active contact therefore has its
specified spare. That spare is passive, since it is never a first
coordinate on this list. The map to spares is injective.

After at least one extension a positive exception $(b,d)$ is repairable.
Flip $b,d$ and the matched neighbour of $b$. The exterior gains two,
leaving $b$ free. The spare of $d$ is free and differs from the free
far tip by the absence of squares. Guard $d$ and the spare if a
contact. The request $h=-2$ passes all $63\cdot2\cdot4=504$ tests.
These choices give a nonzero total length, either end and a spare
which is ordinary or one of three other positive slots.

At length zero, complement all signs and exchange the seed labels by
$(1\ 2)(4\ 5)(6\ 7)(8\ 9)$, transporting incidences as well. This
exchanges ends and swaps $a,b$ and $c,d$. The body differs from the
original word exactly at $0,1,2,3$. Reverse that fork to restore the
displayed phase. The chosen positive exception is now negative on the
other end, with its exterior properties unchanged under sign reversal.
Thus whenever there is activity we may extend through a negative
$(a,c)$.

\subsection{Why there must be activity}
Suppose instead all contacts are passive. For a different-owner edge
$ij$ between contacts, with $i$ negative, flip both and guard both
and any different-owner contact spares $z,y$ in order. A sibling spare
needs no further guard. The two spares have opposite signs and are free.
For $h=0$, $64\,502$ of $529\,536$ choices fail. Replacing all retired
positions by the same anonymous negative label leaves just 50 possible
failed tuples $(i,j,z,y)$.

The graph of different-owner edges has maximum degree two and has at
most four positive vertices. Its nontrivial components are alternating
paths on two to nine vertices or cycles on six or eight. Enumerate
ordered alternating sequences, using each named slot at most once.
Each occurrence of the anonymous label represents a separate vertex.
For each edge read the previous and next labels as spares, omitting
missing neighbours. For a cycle use cyclic order. Among $34\,396$
oriented paths and $13\,536$ rooted oriented cycles, no sequence has
all its edge tuples in the 50-element set. Thus one edge gives balance.
The search even allows edges incompatible with the owners' identities.

In the absence of such edges, consider first a proper exterior. The
owner of slot $d$ at either end has a single seam and the contact is
real. If its exterior component met only this owner, signed degree
summation would give three times an integer equal to $\pm1$. A proper
component has no attached leaves. Hence some component joins contacts
of different owners. Apply Lemma~\ref{pathlemma}\row{i} and the pair
or three-contact test of Table~\ref{requests}.

If there is a match, minimize its distance from the contacts as in
\secref{paths}. A newly
active contact would already require a different-owner edge by
\secref{active}, impossible with the same boundary. Three successive
matched vertices in the exterior still satisfy
Lemma~\ref{walking}\row{i} by the original fork. For two matched
neighbours that are not mates, use the three-vertex flip and guard the
predecessor if it is a contact, with $h=-2\sg(u)$. Without a contact
recipient the two original phases supply either excess.

The path flip, including the mated case, uses the first row of the table.
For an extra contact at $v_1$ with $d>2$, use the short triple and the
pair test. At $d=2$ flip one of the two contacts, $u$ and the matched
neighbour, guarding both contacts. The other contact takes $u$, the
far tip takes the changed matched site and the chosen contact takes its
spare. The fourth row supplies a successful choice. This excludes the
fully passive alternative.

\subsection{A repeated contact ends the construction}
Consider the forced negative extension. The matched $M$ cannot be a
contact. The vertex $J$ cannot be adjacent to $M$, since both are
positive and $J$ is externally free. This gives exactly the four new
edges specified above. The new $a$ is a free noncontact by privacy,
the new $b$ was matched, and they have opposite signs. The new $d$
was free by passivity of $J$. It cannot be the new $a$ by the absence
of squares, nor the new $b$ by sign. The only possible repetition is
therefore the new $d$ coinciding with an unconsumed negative contact
$h_0$, including the slot just retired.

In this case the remaining neighbour $w$ of $h_0$ is positive and
free. Otherwise before enlargement $h_0$ would have been active with
spare $J$, duplicating the spare of $V$. Flip $h_0$ once. Now $h_0w$
agrees, so require \emph{both} occurrences of $h_0$ to have code 2
and likewise $w$ if a contact. The exterior gained two, so request
$h=-2$. On either enlarged end of positive length, $h_0$ is an
opposite-end negative slot or one marked retired slot on either side.
The vertex $w$ is ordinary or one of four positive slots. All $10\,720$
requests pass. In particular the physical vertex receives no second
agreement.

Without repetition all new contacts are distinct and free. The mate of
$M$ has lost it, the proper tip remained free and $J$ was passive. If
$M$ is an original leaf the first two new contacts are its fixed ends.
Neither can start a further extension. The surviving old contacts
cannot gain exterior agreements. This establishes every invariant
needed at the next step.

Each extension absorbs three distinct real vertices. A finite graph
cannot support this indefinitely. This proves Lemma~\ref{striplemma}
and completes the proof of Theorem~\ref{main}. \hfill$\square$

\appendix
\section{Finite verification}\label{appendix}

The accompanying file \texttt{verify.py} generates its instances from
the definitions in the text. The command \texttt{python3 verify.py}
runs the five suites in Table~\ref{suiteindex}. It uses only the Python
standard library. Run with assertions enabled. Each suite may be
selected separately, for example \texttt{python3 verify.py run strip}.
No stored table is needed by these calculations.

\begin{table}[htb]
\caption{The five finite calculations used in the proof.}\label{suiteindex}
\centering\small
\begin{tabular}{@{}lp{.72\linewidth}@{}}
\toprule
Suite & Calculation\\ \midrule
\test{reductions} & The Petersen comparisons in Lemma~\ref{pet} and
the expansions in Lemma~\ref{forbidden}.\\
\test{walks} & Paths below cost $m$ in Lemmas~\ref{walking} and~\ref{born}.\\
\test{caps} & The opposite rings of Lemma~\ref{walking} and all
boundary choices in Lemma~\ref{auxlemma}.\\
\test{patches} & Generation of Table~\ref{localcounts} and an
incidence check of each of the 602 replacements.\\
\test{strip} & The seed, Lemma~\ref{padding}, the marked placements,
the contact paths and cycles, and the repeated contact.\\
\bottomrule
\end{tabular}
\end{table}

\key{Local certificates}
The file \texttt{witnesses.jsonl} contains one record per retained
partition. The command \texttt{python3 verify.py audit} reconstructs
each incidence graph from its record. It counts agreeing edges at
every vertex in both words and checks the increase by one in the
number of positive vertices. It then regenerates the entire list for
comparison. This separates checking a proposed word from finding it.
The coverage of the cases is established in
Sections~\ref{negative} and~\ref{end}.

\key{Additional checks}
The command \texttt{python3 verify.py run all} also makes the following
comparisons.
\begin{enumerate}
\item For lengths $(0,0),(1,0),(0,1)$, enumerate signings on the full
body without using the transfer relation. For all
$4^8+2\cdot4^9=589\,824$ boundary words, the attainable charge sets
agree with the transfer calculation.
\item Repeat the Petersen comparisons for the two expanded squares
of \cite[\S2]{L}. These additional reductions are unnecessary for
Theorem~\ref{main}.
\end{enumerate}

A separate enumeration tests the conclusion through order 16.
Removing a perfect matching leaves cycles on the cubic vertices and
isolated leaves. Enumerate the cycle lengths, allowing two, then all
placements of leaf edges and all pairings of remaining vertices.
Two leaves can be matched together in a connected graph only in $K_2$.
Discard disconnected presentations and search for a signing up to
global reversal, forcing each leaf opposite its neighbour. Of
$210\,294\,171$ connected presentations, $108\,994\,573$ have leaves.
All ten failures are presentations of $\Petersen$. These counts have
multiplicity. The enumeration is separate from the proof for arbitrary
order.

\section*{Data Availability Statement}
A computational verification suite is included in the ancillary files of this arXiv submission. It forms an integral part of the proof and contains the certificates and reference results.

\section*{Acknowledgements}
The author had been investigating the Ban--Linial conjecture for a long time
through exclusively human research, prior to the appearance of Liu's preprint
\cite{L}. The present work goes beyond Liu's preprint by proving the stronger
perfect-matching conjecture of Esperet, Mazzuoccolo and Tarsi (formulated as a
separate conjecture in their 2017 paper in the \emph{Journal of Graph Theory} \cite{E}).


\begin{thebibliography}{99}
\small\setlength{\itemsep}{5pt plus .6pt}
\bibitem{Claw} M.~Abreu, J.~Goedgebeur, D.~Labbate and G.~Mazzuoccolo,
\href{https://doi.org/10.1016/j.dam.2018.03.016}{A note on 2-bisections of claw-free cubic graphs},
\emph{Discrete Appl. Math.} \textbf{244} (2018), 214--217.
\bibitem{A} M.~Abreu, J.~Goedgebeur, D.~Labbate and G.~Mazzuoccolo,
\href{https://doi.org/10.1002/jgt.22462}{Colourings of cubic graphs inducing isomorphic monochromatic subgraphs},
\emph{J. Graph Theory} \textbf{92} (2019), 415--444.
\bibitem{Tree} M.~Abreu, T.~Kaiser, D.~Labbate and G.~Mazzuoccolo,
\href{https://doi.org/10.37236/6008}{Treelike snarks},
\emph{Electron. J. Combin.} \textbf{23} (2016), no. 3, Paper 3.54.
\bibitem{B} A.~Ban and N.~Linial,
\href{https://doi.org/10.1002/jgt.21909}{Internal partitions of regular graphs},
\emph{J. Graph Theory} \textbf{83} (2016), 5--18.
\bibitem{Snarks} G.~Brinkmann, J.~Goedgebeur, J.~H\"agglund and K.~Markstr\"om,
\href{https://doi.org/10.1016/j.jctb.2013.05.001}{Generation and properties of snarks},
\emph{J. Combin. Theory Ser. B} \textbf{103} (2013), 468--488.
\bibitem{CL} Q.~Cui and Q.~Liu,
\href{https://doi.org/10.1016/j.dam.2018.09.003}{2-bisections in claw-free cubic multigraphs},
\emph{Discrete Appl. Math.} \textbf{257} (2019), 325--330.
\bibitem{CL3} Q.~Cui and W.~Liu,
\href{https://doi.org/10.1016/j.dam.2020.04.033}{A note on 3-bisections in subcubic graphs},
\emph{Discrete Appl. Math.} \textbf{285} (2020), 147--152.
\bibitem{DPS} S.~Das, A.~Pokrovskiy and B.~Sudakov,
\href{https://doi.org/10.1016/j.jctb.2021.08.003}{Isomorphic bisections of cubic graphs},
\emph{J. Combin. Theory Ser. B} \textbf{151} (2021), 465--481.
\bibitem{DN} M.~DeVos and K.~Nurse,
On the Ban--Linial conjecture,
preprint (2025), \href{https://arxiv.org/abs/2512.18913}{\mbox{arXiv:2512.18913}}.
\bibitem{EO} S.~Eom and K.~Ozeki,
\href{https://doi.org/10.1007/s00373-023-02611-5}{A 2-bisection with small number of monochromatic edges of a claw-free cubic graph},
\emph{Graphs Combin.} \textbf{39} (2023), Paper 17.
\bibitem{Many} L.~Esperet, F.~Kardo\v{s}, A.~D.~King, D.~Kr\'al' and S.~Norine,
\href{https://doi.org/10.1016/j.aim.2011.03.015}{Exponentially many perfect matchings in cubic graphs},
\emph{Adv. Math.} \textbf{227} (2011), 1646--1664.
\bibitem{EM} L.~Esperet and G.~Mazzuoccolo,
\href{https://doi.org/10.1002/jgt.21778}{On cubic bridgeless graphs whose edge-set cannot be covered by four perfect matchings},
\emph{J. Graph Theory} \textbf{77} (2014), 144--157.
\bibitem{EMT5} L.~Esperet, G.~Mazzuoccolo and M.~Tarsi,
\href{https://doi.org/10.4310/JOC.2016.v7.n2.a12}{The structure of graphs with circular flow number 5 or more, and the complexity of their recognition problem},
\emph{J. Combin.} \textbf{7} (2016), 453--479.
\bibitem{E} L.~Esperet, G.~Mazzuoccolo and M.~Tarsi,
\href{https://doi.org/10.1002/jgt.22118}{Flows and bisections in cubic graphs},
\emph{J. Graph Theory} \textbf{86} (2017), 149--158.
\bibitem{GZ} L.~A.~Goddyn, M.~Tarsi and C.-Q.~Zhang,
On $(k,d)$-colorings and fractional nowhere-zero flows,
\emph{J. Graph Theory} \textbf{28} (1998), 155--161.
\bibitem{Odd} J.~Goedgebeur, E.~M\'a\v{c}ajov\'a and M.~\v{S}koviera,
\href{https://doi.org/10.1016/j.dam.2019.09.020}{The smallest nontrivial snarks of oddness 4},
\emph{Discrete Appl. Math.} \textbf{277} (2020), 139--162.
\bibitem{GMZ} J.~Goedgebeur, D.~Mattiolo and G.~Mazzuoccolo,
\href{https://doi.org/10.1016/j.disc.2020.112026}{Computational results and new bounds for the circular flow number of snarks},
\emph{Discrete Math.} \textbf{343} (2020), Paper 112026.
\bibitem{H} R.-X.~Hao, Y.~Luo and E.~M\'a\v{c}ajov\'a,
2-quasi-bisections of subcubic graphs,
preprint (2026), \href{https://arxiv.org/abs/2612.10042v1}{\mbox{arXiv:2612.10042v1}}.
\bibitem{J} F.~Jaeger,
\href{https://doi.org/10.1090/S0002-9939-1976-0427156-5}{Balanced valuations and flows in multigraphs},
\emph{Proc. Amer. Math. Soc.} \textbf{55} (1976), 237--242.
\bibitem{LLS} C.~Lee, P.-S.~Loh and B.~Sudakov,
\href{https://doi.org/10.1016/j.jctb.2013.06.002}{Bisections of graphs},
\emph{J. Combin. Theory Ser. B} \textbf{103} (2013), 599--629.
\bibitem{Li} X.~Li, R.-X.~Hao, Y.~Luo and S.~Liu,
\href{https://doi.org/10.1002/jgt.70080}{Ban--Linial's conjecture and Halin snarks},
\emph{J. Graph Theory} \textbf{113} (2026), 527--537.
\bibitem{L} M.~Liu,
Exact bisections of bridgeless cubic graphs,
preprint, \href{https://hexagonmath.org/2612.00887v1}{Hexagon~2612.00887v1} (2026).
\bibitem{LHLZ} S.~Liu, R.-X.~Hao, R.~Luo and C.-Q.~Zhang,
\href{https://doi.org/10.1016/j.disc.2025.114939}{A note on 2-quasi-bisection of cubic graphs with oddness 2},
\emph{Discrete Math.} \textbf{349} (2026), Paper 114939.
\bibitem{Lov} L.~Lov\'asz,
On decomposition of graphs,
\emph{Studia Sci. Math. Hungar.} \textbf{1} (1966), 237--238.
\bibitem{Worse} E.~M\'a\v{c}ajov\'a, G.~Mazzuoccolo, V.~Mkrtchyan and J.~P.~Zerafa,
\href{https://doi.org/10.1016/j.ejc.2023.103832}{Some snarks are worse than others},
\emph{European J. Combin.} \textbf{117} (2024), Paper 103832.
\bibitem{MSc} E.~M\'a\v{c}ajov\'a and M.~\v{S}koviera,
\href{https://doi.org/10.1016/j.jctb.2021.04.004}{Cubic graphs that cannot be covered with four perfect matchings},
\emph{J. Combin. Theory Ser. B} \textbf{150} (2021), 144--176.
\bibitem{MSi} E.~M\'a\v{c}ajov\'a and M.~\v{S}koviera,
\href{https://doi.org/10.1137/20M1359407}{Perfect matching index versus circular flow number of a cubic graph},
\emph{SIAM J. Discrete Math.} \textbf{35} (2021), 1287--1297.
\bibitem{MS} A.~Mamleev and D.~Shapko,
Every cubic graph admits a 2-quasi-bisection,
preprint (2026), \href{https://arxiv.org/abs/2611.41176v1}{\mbox{arXiv:2611.41176v1}}.
\bibitem{MM} D.~Mattiolo and G.~Mazzuoccolo,
\href{https://doi.org/10.1007/s00373-021-02275-z}{On 3-bisections in cubic and subcubic graphs},
\emph{Graphs Combin.} \textbf{37} (2021), 743--746.
\bibitem{Maz} G.~Mazzuoccolo,
\href{https://doi.org/10.1002/jgt.20545}{The equivalence of two conjectures of Berge and Fulkerson},
\emph{J. Graph Theory} \textbf{68} (2011), 125--128.
\bibitem{P} J.~Petersen,
\href{https://doi.org/10.1007/BF02392606}{Die Theorie der regul\"aren graphs},
\emph{Acta Math.} \textbf{15} (1891), 193--220.
\bibitem{Seymour} P.~D.~Seymour,
\href{https://doi.org/10.1016/0095-8956(81)90058-7}{Nowhere-zero 6-flows},
\emph{J. Combin. Theory Ser. B} \textbf{30} (1981), 130--135.
\bibitem{Steffen} E.~Steffen,
Circular flow numbers of regular multigraphs,
\emph{J. Graph Theory} \textbf{36} (2001), 24--34.
\bibitem{T} W.~T.~Tutte,
\href{https://doi.org/10.1112/jlms/s1-22.2.107}{The factorization of linear graphs},
\emph{J. London Math. Soc.} \textbf{22} (1947), 107--111.
\bibitem{Wood} D.~R.~Wood,
\href{https://doi.org/10.37236/7406}{Defective and clustered graph colouring},
\emph{Electron. J. Combin.} \textbf{DS23} (2018), Dynamic Survey.
\bibitem{Z} J.~P.~Zerafa,
\href{https://doi.org/10.1002/jgt.22837}{Ban--Linial's conjecture and treelike snarks},
\emph{J. Graph Theory} \textbf{101} (2022), 511--520.
\end{thebibliography}
\end{document}